\documentclass[preprint,3p]{elsarticle}

\journal{Engineering with Computers}
\usepackage[utf8]{inputenc}
\usepackage{bm}
\usepackage{amsmath}
\usepackage{amsfonts}
\usepackage{amssymb}
\usepackage{amsthm}
\usepackage[hidelinks]{hyperref}
\hypersetup{colorlinks=true,linkcolor=blue,urlcolor=blue,citecolor=blue}
\usepackage{booktabs}
\usepackage{graphicx}
\usepackage{float}
\usepackage{subcaption}
\usepackage{algorithm}
\usepackage{algpseudocode}
\usepackage{array}
\usepackage{multirow}
\usepackage{cleveref}
\crefformat{appendix}{#2#1#3}
\Crefformat{appendix}{#2#1#3}
\usepackage[labelfont=bf,labelsep=period]{caption}
\numberwithin{equation}{section}

\newcommand{\R}{\mathbb{R}}
\newcommand{\Om}{\Omega}
\newcommand{\abs}[1]{\left\lvert #1\right\rvert}
\newcommand{\norm}[1]{\left\lVert #1\right\rVert}
\newcommand{\E}{\mathbb{E}}
\newcommand{\V}{\mathbb{V}}
\newcommand{\Prob}{\mathbb{P}}
\newcommand{\dx}{\,\mathrm{d}\bm{x}}

\DeclareMathOperator*{\essinf}{\text{ess inf}}

\newcommand{\orcid}[1]{\href{https://orcid.org/#1}{\texorpdfstring{\includegraphics*[width=8pt]{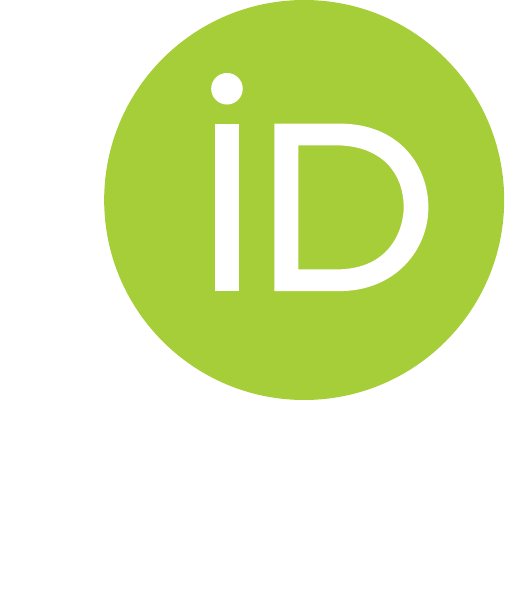}}~~}{}}

\newtheorem{definition}{Definition}
\newtheorem{proposition}{Proposition}
\newtheorem{remark}{Remark}

\begin{document}
\baselineskip14pt
\sloppy

\begin{frontmatter}

\title{Machine Learning-Derived Stochastic Quadrature Rules for High-Order, Multidimensional Spaces with Controlled Spatial Bias}

\author[bcam,upv]{Tomas Teijeiro\orcid{0000-0002-2175-7382}\corref{cor1}}
\cortext[cor1]{Corresponding author}
\ead{tteijeiro@bcamath.org}

\author[upv]{Alejandro Duque\orcid{}}
\author[cunef]{Jamie M. Taylor\orcid{0000-0002-5423-828X}}
\author[upv,bcam,ikerbasque]{David Pardo\orcid{0000-0002-1101-2248}}

\address[bcam]{BCAM -- Basque Center for Applied Mathematics,
Bilbao, Basque Country, Spain}
\address[cunef]{Department of Mathematics, CUNEF Universidad,
Madrid, Spain}
\address[upv]{University of the Basque Country (UPV/EHU),
Leioa, Basque Country, Spain}
\address[ikerbasque]{Ikerbasque -- Basque Foundation for Sciences,
Bilbao, Basque Country, Spain}

\begin{abstract}
High-order discretisations and neural-network PDE solvers require repeated numerical integration of functions whose effective polynomial degree and spatial frequency content are unknown a priori. Deterministic Gaussian-type rules achieve high polynomial exactness with few points, but evaluate the integrand at fixed nodes that neural networks can overfit during training. Monte Carlo sampling avoids overfitting and is unbiased, but ignores polynomial regularity and suffers from high gradient variance.

We introduce a two-stage framework for constructing stochastic quadrature rules that combine polynomial exactness in every realisation with controlled spatial bias. First, optimisation-based parameterisations generate a large ensemble of distinct quadrature rules exact on a predefined polynomial or trunk space, using additional points beyond the Gaussian minimum to obtain spatial diversity and, when desired, strictly positive weights. Second, keeping all nodes and weights fixed, we formulate the selection of rule probabilities as a convex, simplex-constrained quadratic program solved via symmetry-reduced FISTA, so that the expected weighted point distribution approaches uniformity on a histogram partition. We train with the squared $L^2$ histogram discrepancy and evaluate the resulting coarse-grained bias via the $L^\infty$ and $L^2$ discrepancies.

Experiments in 1D and 2D characterise the interplay between polynomial degree $p$, point count $q$, weight positivity, and histogram resolution. Once $q$ crosses a coverage threshold, positive-weight ensembles achieve coarse-grained discrepancies below $4\times 10^{-7}$ in 1D (up to $p=11$) and below $9\times 10^{-7}$ in 2D trunk spaces ($p\in\{3,5,7\}$). In Deep-Ritz benchmarks for the Poisson equation, the optimised stochastic rules suppress the divergence caused by biased uniform rule sampling and reduce relative $H_0^1$ errors by $8\text{--}75\times$ in 1D and $16\text{--}29\times$ in 2D compared with Monte Carlo at matched evaluation budgets.
\end{abstract}


\end{frontmatter}

%%%%%%%%%%%%%%%%%%%%%%%%%%%%%%%%%%%%%%%%%%%%%%%%%%%%%%%%%%%%%%%%%%%%%%%%%%%%%%%
\section{Introduction}
\label{sec:introduction}
%%%%%%%%%%%%%%%%%%%%%%%%%%%%%%%%%%%%%%%%%%%%%%%%%%%%%%%%%%%%%%%%%%%%%%%%%%%%%%%

Numerical integration is a fundamental operation in computational science and engineering. In finite element and isogeometric methods, it is required for the assembly of discrete operators and load vectors~\cite{Huebner2001,Hughes2005,Szabo2011}. In variational and physics-informed machine learning, it is used to approximate objective functions and their gradients during training~\cite{E2018,Karniadakis2021}. The cost and accuracy of the quadrature rule can therefore have a direct impact on both the efficiency of the solver and the accuracy of the approximated solution.

Classical Gaussian-type quadrature rules are designed to integrate a predefined polynomial or spline space exactly while using a small number of points~\cite{Davis1984,hughes_efficient_2010}. Their efficiency makes them especially attractive in high-order finite element methods, where the relevant integrands are often products of polynomial basis functions and their derivatives. However, neural-network trial functions do not belong to a fixed polynomial space. Their effective degree, spatial localisation, and frequency content evolve during training and are generally unknown a priori. A deterministic quadrature rule can consequently become part of the optimisation problem: the network may reduce the discrete loss at the quadrature points without producing a corresponding reduction in the underlying continuous functional~\cite{riveraQuadratureRulesSolving2022}.

Monte Carlo integration avoids this fixed-point effect by refreshing the integration points. It also provides an unbiased estimate under minimal assumptions~\cite{Caflisch1998}. Its main limitation is that it does not exploit the local regularity or polynomial structure of the integrand. The resulting root-mean-square error generally decays as $\mathcal{O}(N^{-1/2})$, where $N$ is the number of function evaluations. The associated gradient noise can limit the accuracy attained by variational neural solvers~\cite{E2018,riveraQuadratureRulesSolving2022}. Randomised quasi-Monte Carlo and stratified methods reduce this variance~\cite{Owen1997,Caflisch1998}, but they do not generally provide exactness on application-specific polynomial or trunk spaces~\cite{Arnold2011,Teijeiro2025}.

These observations motivate stochastic quadrature rules that combine properties of deterministic high-order integration and Monte Carlo sampling. Ideally, every rule should be exact on a target polynomial space, while the expected spatial distribution of weighted points should be uniform across the integration domain. The first property provides high-order accuracy for smooth integrands. The second reduces persistent spatial bias when the integrand lies outside the exactness space. Strictly positive weights are also a desirable property because they preserve the non-negativity of discretised norm and energy functionals, while avoiding numerical instabilities caused by cancellation between large signed contributions~\cite{Davis1984,riveraQuadratureRulesSolving2022}.

Our previous work~\cite{Teijeiro2025} introduced an optimisation-based method for constructing exact multidimensional quadrature rules tailored to finite element trunk spaces~\cite{Arnold2011} (building on earlier machine-learning quadrature discovery in~\cite{Teijeiro2023}). The main objective was to reduce the number of integration points to lower the computational cost, but the method has an interesting property: the resulting rules are non-unique, making it possible to generate large families with different point locations and weights. Uniformly sampling this family, however, does not generally produce a uniform expected weighted point distribution. The procedure tends to generate more rules near configurations related to classical Gaussian rules, creating a systematic expectation bias for functions outside the polynomial exactness space.

In this work, we introduce a second optimisation stage that assigns non-uniform probabilities to the precomputed rules. We partition the reference domain into equal-volume bins and optimise the rule probabilities so that the expected weight assigned to every bin matches the bin volume (i.e., a uniform spatial distribution). Since the point locations and quadrature weights remain fixed, the resulting probability optimisation is a convex quadratic program over the probability simplex, which we solve using an accelerated projected gradient method (the Fast Iterative Shrinkage-Thresholding Algorithm - FISTA)~\cite{Beck2009,odonoghue_adaptive_2015}. Working on a histogram partition also clarifies the scope of the guarantee: matching the bin volumes controls the integration bias for functions resolved at the bin scale, while finer variations within each bin decrease proportionally to the bin width and are evaluated on finer grids and oscillatory test functions.

The main contributions of this work are:
\begin{itemize}
    \item A two-stage construction of stochastic quadrature rules in which every realisation is exact on a predefined polynomial or trunk space.
    \item A convex simplex-constrained quadratic formulation of the probability-optimisation stage, solved via symmetry-reduced FISTA.
    \item A duality-based characterisation of the projected $L^\infty$, $L^2$, and $L^1$ histogram bias metrics, together with a continuous-to-projected bias decomposition for Lipschitz integrands and an idealised continuum stability analysis for perturbed Deep-Ritz minimisers.
    \item A theoretical and numerical characterisation of the point-count threshold $q$ required to achieve full spatial coverage as a function of polynomial order $p$ and weight positivity, explaining the exponential decay of the discrepancy in the boundary-limited regime.
    \item A validation on one- and two-dimensional Deep-Ritz Poisson benchmarks that isolates the roles of spatial bias, weight positivity, and gradient variance relative to Monte Carlo, stratified sampling, and vanishing-residual losses.
\end{itemize}

The proposed approach also has clear limitations that define the scope of this work. Methodologically, achieving spatial diversity and uniform bin coverage requires more quadrature points per rule than classical deterministic Gaussian rules, and representing the expected weight distribution on a Cartesian histogram scales exponentially with spatial dimension ($M=B^d$), limiting direct histogram matching to low-dimensional elements. Within the scope of this study, our numerical experiments are restricted to one- and two-dimensional domains.

The remainder of this manuscript is organised as follows. \Cref{sec:framework} introduces deterministic and stochastic quadrature rules and distinguishes polynomial exactness from continuous and coarse-grained unbiasedness. \Cref{sec:method} presents the two-stage construction and probability optimisation problem. \Cref{sec:baselines} discusses positive versus signed weights, generic interpolatory constructions, and the scaling of the point budget $q$. \Cref{sec:results} reports the numerical characterisation in one and two dimensions, and \cref{sec:deepritz} evaluates the rules in a Deep-Ritz solver. Finally, \cref{sec:discussion,sec:conclusions} discuss the main findings, limitations, and conclusions.

%%%%%%%%%%%%%%%%%%%%%%%%%%%%%%%%%%%%%%%%%%%%%%%%%%%%%%%%%%%%%%%%%%%%%%%%%%%%%%%
\section{Mathematical framework}
\label{sec:framework}
%%%%%%%%%%%%%%%%%%%%%%%%%%%%%%%%%%%%%%%%%%%%%%%%%%%%%%%%%%%%%%%%%%%%%%%%%%%%%%%

Let $\Om\subset\R^d$ be a bounded domain with volume $\abs{\Om}=1$. We primarily consider the reference hypercube $\Om=[0,1]^d$. The formulation extends directly to domains of arbitrary size by rescaling the domain volume and the quadrature weights.

\subsection{Deterministic quadrature rules}

\begin{definition}[Quadrature rule]
A quadrature rule with $q$ points is a collection
\begin{equation}
    Q=\{(\bm{x}_i,w_i)\}_{i=1}^q,
    \qquad
    \bm{x}_i\in\Om,
    \qquad
    \sum_{i=1}^q w_i=\abs{\Om}.
    \label{eq:det_rule}
\end{equation}
Its application to a function $f$ is
\begin{equation}
    Q(f)=\sum_{i=1}^q w_i f(\bm{x}_i)
    \approx
    I(f):=\int_\Om f(\bm{x})\dx.
    \label{eq:quadrature_application}
\end{equation}
\end{definition}

Let $\mathcal{V}_p\subset C(\Om)$ denote a finite-dimensional target space of degree $p$. Depending on the application, $\mathcal{V}_p$ may be a tensor-product polynomial space, a total-degree polynomial space, or a trunk space~\cite{Arnold2011}.

\begin{definition}[Polynomial exactness]
A quadrature rule $Q$ is exact on $\mathcal{V}_p$ if
\begin{equation}
    Q(v)=I(v)
    \qquad
    \text{for every }v\in\mathcal{V}_p.
    \label{eq:exactness}
\end{equation}
\end{definition}

The weights are called positive if $w_i>0$ for all $i$. Unless otherwise stated, the term signed rule refers to a rule in which negative weights are permitted.

\subsection{Stochastic quadrature rules}

\begin{definition}[Finite stochastic quadrature rule]
Let $Q_1,\ldots,Q_n$ be deterministic quadrature rules. A finite stochastic quadrature rule is the ensemble
\begin{equation}
    \mathcal{Q}_{\bm{\pi}}
    =
    \{(Q_j,\pi_j)\}_{j=1}^n,
    \qquad
    \bm{\pi}\in\Delta_n,
    \label{eq:stochastic_rule}
\end{equation}
where
\begin{equation}
    \Delta_n
    =
    \left\{
        \bm{\pi}\in\R^n:
        \pi_j\geq 0,\quad
        \sum_{j=1}^n\pi_j=1
    \right\}
    \label{eq:simplex}
\end{equation}
is the probability simplex. At every integration call, a single rule $Q_j$ is sampled with probability $\pi_j$ and used to evaluate $\mathcal{Q}_{\bm{\pi}}(f)=Q_j(f)$.
\end{definition}

The expected value of the stochastic estimator is
\begin{equation}
    \E_{\bm{\pi}}[\mathcal{Q}_{\bm{\pi}}(f)]
    =
    \sum_{j=1}^n\pi_jQ_j(f)
    =
    \sum_{j=1}^n\sum_{i=1}^q
    \pi_j w_{i,j}f(\bm{x}_{i,j}).
    \label{eq:expected_quadrature}
\end{equation}

\begin{proposition}[Preservation of exactness]
\label{prop:preserve_exactness}
If every constituent rule $Q_j$ is exact on $\mathcal{V}_p$, then $\mathcal{Q}_{\bm{\pi}}$ is exact on $\mathcal{V}_p$ in every realisation and in expectation, for any probability vector $\bm{\pi}\in\Delta_n$.
\end{proposition}
Indeed, for every $v\in\mathcal{V}_p$, exactness of each rule gives $Q_j(v)=I(v)$ in every realisation, and linearity of expectation yields $\E_{\bm{\pi}}[\mathcal{Q}_{\bm{\pi}}(v)]=\sum_{j=1}^n\pi_j I(v)=I(v)$ since $\sum_{j=1}^n\pi_j=1$.

\subsection{Continuous and coarse-grained unbiasedness}

A stochastic quadrature rule is unbiased for a function $f$ if
\begin{equation}
    \E_{\bm{\pi}}[\mathcal{Q}_{\bm{\pi}}(f)]=I(f).
    \label{eq:function_unbiasedness}
\end{equation}
It is unbiased on a function space $\mathcal{F}$ if \cref{eq:function_unbiasedness} holds for every $f\in\mathcal{F}$.

\begin{proposition}[Limitation of finite ensembles]
\label{prop:finite_impossibility}
Let $\Om$ have positive volume and let $\mathcal{Q}_{\bm{\pi}}$ contain finitely many $q$-point quadrature rules. Then $\mathcal{Q}_{\bm{\pi}}$ cannot be unbiased on the entire space of continuous functions $C(\Om)$.
\end{proposition}
This limitation follows directly from the fact that the ensemble $\mathcal{Q}_{\bm{\pi}}$ evaluates any integrand $f$ only at the finite set of nodes $S=\{\bm{x}_{i,j}:1\leq i\leq q,\ 1\leq j\leq n\}$ (at most $nq$ points in total). One can always construct a smooth, non-negative continuous function $f\in C(\Om)$ that vanishes at every node in $S$ while being strictly positive elsewhere in $\Om$, giving $\E_{\bm{\pi}}[\mathcal{Q}_{\bm{\pi}}(f)]=0\neq I(f)>0$.

Accordingly, throughout this work the term \emph{coarse-grained unbiasedness} refers to matching the uniform spatial distribution after projection onto a finite-dimensional histogram partition of $\Om$. It does not imply exact unbiasedness for arbitrary continuous functions.

%%%%%%%%%%%%%%%%%%%%%%%%%%%%%%%%%%%%%%%%%%%%%%%%%%%%%%%%%%%%%%%%%%%%%%%%%%%%%%%
\section{Construction of stochastic quadrature rules}
\label{sec:method}
%%%%%%%%%%%%%%%%%%%%%%%%%%%%%%%%%%%%%%%%%%%%%%%%%%%%%%%%%%%%%%%%%%%%%%%%%%%%%%%

\begin{figure}[t]
    \centering
    \includegraphics[width=\linewidth]{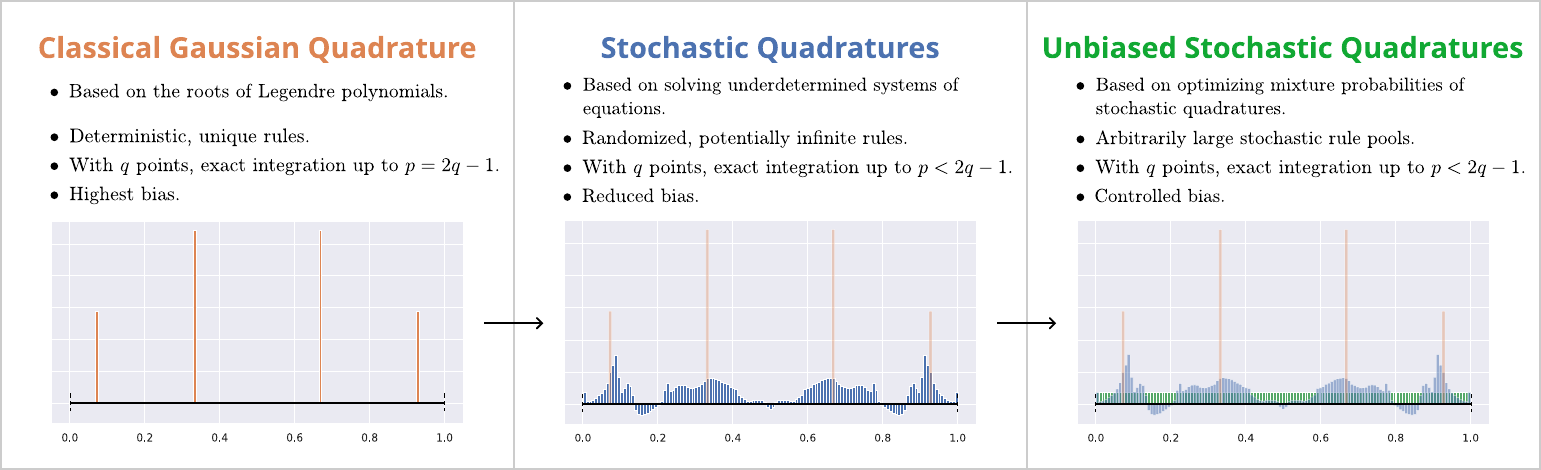}
    \caption{Overview of the proposed two-stage framework starting from deterministic Gaussian-type quadrature rules (left): Stage~1 generates an ensemble of exact rules with uniform probabilities (middle), and Stage~2 optimises the rule probabilities to flatten the projected expected weight distribution (right).}
    \label{fig:overview}
\end{figure}

\autoref{fig:overview} illustrates the two-stage methodology used to construct polynomially exact stochastic quadrature rules with controlled spatial bias. Starting from a polynomial or trunk space $\mathcal{V}_p$ of degree $p$, a classical deterministic Gaussian-type rule uses the minimum number of points $q$, yielding unique and isolated point configurations and concentrating the integration weights at fixed locations. To overcome this limitation, our construction proceeds in two stages:
\begin{enumerate}
    \item \textbf{Stage 1 (Randomised rule generation):} By increasing the number of points $q$ beyond the minimum required for exactness on $\mathcal{V}_p$, the non-linear system of polynomial exactness equations~\cite{Teijeiro2025} becomes underdetermined. We solve this system repeatedly from random initialisations to generate a large pool of $n$ distinct rules $\{Q_j\}_{j=1}^n$, each exact on $\mathcal{V}_p$. Equipping this pool with uniform probabilities $\pi_j = 1/n$ already spreads the points across $\Om$, but the expected weighted point distribution remains visibly concentrated near classical Gaussian nodes (\autoref{fig:overview}, middle).
    \item \textbf{Stage 2 (Probability optimisation):} Keeping the points and weights of every rule fixed, we optimise the selection probabilities $\bm{\pi}\in\Delta_n$ so that the total weight (or mass) distribution across a regular grid partition of $\Om$ becomes as uniform as possible (\autoref{fig:overview}, right).
\end{enumerate}

\subsection{Stage 1: generation of exact randomised rules}
\label{sec:stage1}

The first stage follows the optimisation methodology introduced in~\cite{Teijeiro2025}. Given a basis $\{v_k\}_{k=1}^K$ of $\mathcal{V}_p$ and its Gram matrix $G_{k,\ell}=\int_\Om v_k(\bm{x})v_\ell(\bm{x})\dx$, we seek point coordinates $\bm{x}_i\in\Om$ and weights $w_i$ that integrate every basis function exactly:
\begin{equation}
    \sum_{i=1}^q w_i v_k(\bm{x}_i)
    =
    \int_\Om v_k(\bm{x})\dx,
    \qquad
    k=1,\ldots,K,
    \label{eq:moment_conditions}
\end{equation}
where the target integrals $\int_\Om v_k(\bm{x})\dx$ are classically referred to as the moments of the basis on $\Om$.

Writing $r_k(\bm{x},\bm{w})=\sum_{i=1}^q w_i v_k(\bm{x}_i)-\int_\Om v_k(\bm{x})\dx$ for the exactness residual vector, the Riesz norm of the exactness error on $\mathcal{V}_p$, $\mathcal{L}_{\mathrm{exact}}(\bm{x},\bm{w})=\bm{r}^\top G^{-1}\bm{r}$, is minimised in 64-bit floating-point arithmetic using gradient-based optimisation (Yogi~\cite{NEURIPS18_adaptive}) with independent random restarts. A candidate rule is accepted when $\mathcal{L}_{\mathrm{exact}}$ falls below $10^{-22}$ in one dimension and $10^{-16}$ in two dimensions, corresponding to pointwise residuals $\max_k\abs{r_k}$ below $2\times 10^{-12}$ and $8\times 10^{-10}$, respectively.

For fixed $p$, increasing $q$ makes the system more underdetermined and creates additional degrees of freedom in the coordinates and weights. This overparameterisation is essential in the present setting. When $q$ is close to the minimum needed for exactness, the solutions cluster near classical deterministic configurations. Increasing $q$ allows the optimisation to discover rules with broader spatial coverage, particularly near the boundary of $\Om$.

The initial ensemble of $n_0$ base rules is augmented using the symmetry group of the reference hypercube ($S=2$ reflections in one dimension and the $S=8$ dihedral symmetries of the square in two dimensions), yielding $n=S n_0$ rules. These transformations preserve exactness on symmetric polynomial and trunk spaces and eliminate finite-sample asymmetries in the rule pool.

\subsection{Stage 2: histogram partition and projected density}
\label{sec:stage2}

To quantify and optimise the spatial uniformity of the ensemble, we formalise a histogram partition of the domain. Let
\begin{equation}
    \mathcal{P}_h
    =
    \{\Om_b\}_{b=1}^{M}
    \label{eq:partition}
\end{equation}
be a partition of $\Om$ into $M$ disjoint bins $\Om_b$, where $\abs{\Om_b}>0$ denotes the volume of bin $\Om_b$ (length in 1D, area in 2D) and $\sum_{b=1}^M\abs{\Om_b}=\abs{\Om}=1$. For a Cartesian partition of $[0,1]^d$ with $B$ equal subdivisions per coordinate direction, the total number of bins and the uniform bin volume are
\begin{equation}
    M=B^d,
    \qquad
    \abs{\Om_b}=\frac{1}{M}.
    \label{eq:total_bins}
\end{equation}

For rule $Q_j$, we define the quadrature weight (or mass) falling into bin $\Om_b$ as
\begin{equation}
    A_{b,j}
    =
    \sum_{\bm{x}_{i,j}\in\Om_b}w_{i,j}.
    \label{eq:bin_rule_mass}
\end{equation}
The expected weight assigned to bin $\Om_b$ when sampling rules according to $\bm{\pi}\in\Delta_n$ is
\begin{equation}
    m_b(\bm{\pi})
    =
    \sum_{j=1}^n A_{b,j}\pi_j.
    \label{eq:expected_bin_mass}
\end{equation}
In matrix form,
\begin{equation}
    \bm{m}(\bm{\pi})=A\bm{\pi},
    \qquad
    A\in\R^{M\times n}.
    \label{eq:matrix_bin_mass}
\end{equation}
Since each rule has $q$ points, every column of $A$ has at most $q$ non-zero entries, so $A$ is sparse with at most $nq$ non-zeros.

Dividing the expected bin weight by the bin volume $\abs{\Om_b}$ yields the piecewise-constant histogram density
\begin{equation}
    W_h(\bm{x};\bm{\pi})
    =
    \frac{m_b(\bm{\pi})}{\abs{\Om_b}},
    \qquad
    \bm{x}\in\Om_b.
    \label{eq:hist_density}
\end{equation}
For positive quadrature weights, $W_h(\bm{x};\bm{\pi})$ is a non-negative probability density on $\Om$ that integrates to one, and an ideal uniform distribution corresponds to $W_h(\bm{x};\bm{\pi})=1$ everywhere ($m_b(\bm{\pi})=\abs{\Om_b}=1/M$). If negative weights are permitted, $W_h(\bm{x};\bm{\pi})$ still integrates to one over $\Om$, though individual bin values $m_b(\bm{\pi})$ are formed by signed sums of weights.

\subsection{Bias metrics and continuous error decomposition}
\label{sec:bias_metrics}

Let $\mathcal{H}_h$ denote the space of functions that are constant on every bin of $\mathcal{P}_h$. For $f_h\in\mathcal{H}_h$, the projected expectation bias satisfies the exact identity
\begin{equation}
    \E_{\bm{\pi}}[\mathcal{Q}_{\bm{\pi}}(f_h)]-I(f_h)
    =
    \int_\Om
    f_h(\bm{x})
    \left(
        W_h(\bm{x};\bm{\pi})-1
    \right)
    \dx.
    \label{eq:hist_bias_identity}
\end{equation}
\begin{proposition}[Dual characterisation of projected bias]
\label{prop:dual_bias}
Let $1\leq r\leq\infty$ and let $r'$ be its conjugate exponent. Then, if $W_h(\cdot;\bm{\pi})\in \mathcal{H}_h\cap L^{r'}(\Om)$,
\begin{equation}
    \sup_{\substack{f_h\in\mathcal{H}_h\\
                    \norm{f_h}_{L^r(\Om)}\leq1}}
    \abs{
        \E_{\bm{\pi}}[\mathcal{Q}_{\bm{\pi}}(f_h)]-I(f_h)
    }
    =
    \norm{
        W_h(\cdot;\bm{\pi})-1
    }_{L^{r'}(\Om)}.
    \label{eq:dual_bias}
\end{equation}
\end{proposition}

\begin{proof}
Taking $\bm{x}_b\in \Omega_b$ for $b=1,\ldots,M$ arbitrarily, we identify $f_h\in \mathcal{H}_h$ with $\left(\abs{\Omega_b}^{\frac{1}{r}}f_h(\bm{x}_b)\right)_{b=1}^M\in\R^M$ and $W_h(\cdot;\bm{\pi})-1\in \mathcal{H}_h$ with $\left(\abs{\Omega_b}^{\frac{1}{r'}}(W_h(\bm{x}_b;\bm{\pi})-1)\right)_{b=1}^M\in\R^M$. These are bijective isometries from $L^{r}(\Omega)\cap \mathcal{H}_h$ to $\ell^r(\R^M)$ and $L^{r'}(\Omega)\cap \mathcal{H}_h$ to $\ell^{r'}(\R^M)$, respectively. Furthermore, the canonical duality pairing satisfies
\begin{align*}
\sum_{b=1}^M\left(\abs{\Omega_b}^{\frac{1}{r}}f_h(\bm{x}_b)\right)\left(\abs{\Omega_b}^{\frac{1}{r'}}(W_h(\bm{x}_b;\bm{\pi})-1)\right)
&=\sum_{b=1}^M\abs{\Omega_b}\,f_h(\bm{x}_b)\left(W_h(\bm{x}_b;\bm{\pi})-1\right) \\
&= \int_\Om f_h(\bm{x})\left(W_h(\bm{x};\bm{\pi})-1\right)\dx.
\end{align*}
The result therefore follows from the finite-dimensional isometry $(\ell^r(\R^M))^*=\ell^{r'}(\R^M)$.
\end{proof}

The natural integrability space for general integrands is $L^1(\Om)$ ($r=1$), which makes the natural worst-case bias metric the $L^\infty$ discrepancy
\begin{equation}
    \mathcal{E}_\infty(\bm{\pi})
    =
    \norm{
        W_h(\cdot;\bm{\pi})-1
    }_{L^\infty(\Om)}.
    \label{eq:linf_metric}
\end{equation}
Its role in controlling energy-norm errors of perturbed minimisers in the Deep-Ritz method is made precise in \cref{propDRMStability} in an idealised continuum limit, assuming \cref{eq:hist_bias_identity} holds for all integrable $f$, and requires $\mathcal{E}_\infty(\bm{\pi})<1$ for coercivity. For equal-volume bins with $\abs{\Om_b}=1/M$, this metric becomes
\begin{equation}
    \mathcal{E}_\infty(\bm{\pi})
    =
    \max_{1\leq b\leq M}
    \abs{
        \frac{m_b(\bm{\pi})}{\abs{\Om_b}}-1
    }
    =
    \norm{
        MA\bm{\pi}-\bm{1}
    }_\infty.
    \label{eq:linf_discrete}
\end{equation}

Alongside $\mathcal{E}_\infty(\bm{\pi})$, we define the projected $L^2$ and $L^1$ discrepancies corresponding to $r=r'=2$ and $r=\infty, r'=1$ in \cref{prop:dual_bias}, respectively:
\begin{align}
    \mathcal{E}_2(\bm{\pi})
    &=
    \norm{
        W_h(\cdot;\bm{\pi})-1
    }_{L^2(\Om)}
    =
    \sqrt{
        \sum_{b=1}^{M}
        \abs{\Om_b}
        \left(
            \frac{m_b(\bm{\pi})}{\abs{\Om_b}}-1
        \right)^2
    }
    =
    \sqrt{M}\norm{A\bm{\pi}-\frac{1}{M}\bm{1}}_2,
    \label{eq:l2_metric}
    \\
    \mathcal{E}_1(\bm{\pi})
    &=
    \norm{
        W_h(\cdot;\bm{\pi})-1
    }_{L^1(\Om)}
    =
    \norm{
        A\bm{\pi}-\frac{1}{M}\bm{1}
    }_1
    =
    2\sum_{b:\,m_b(\bm{\pi})<1/M}
    \left(
        \frac{1}{M}-m_b(\bm{\pi})
    \right),
    \label{eq:l1_metric}
\end{align}
where the discrete equalities assume equal-volume bins ($\abs{\Om_b}=1/M$), and the last equality in \cref{eq:l1_metric} follows from $\sum_{b=1}^M m_b(\bm{\pi})=1$ (expressing $\mathcal{E}_1(\bm{\pi})$ as twice the total mass deficit of under-populated bins). Because $\abs{\Om}=1$, H\"older's inequality yields $\mathcal{E}_1(\bm{\pi})\leq\mathcal{E}_2(\bm{\pi})\leq\mathcal{E}_\infty(\bm{\pi})$. Whereas $\mathcal{E}_1(\bm{\pi})$ enters directly into the Lipschitz bias decomposition below (\cref{prop:continuous_bias_bound}), $\mathcal{E}_2(\bm{\pi})$ serves as our primary complementary summary metric alongside $\mathcal{E}_\infty(\bm{\pi})$ in the numerical tables: it is simultaneously a tighter lower bound on $\mathcal{E}_\infty(\bm{\pi})$ than $\mathcal{E}_1(\bm{\pi})$, an upper bound on $\mathcal{E}_1(\bm{\pi})$, the square root of the smooth Stage-2 training objective (\cref{sec:training_loss}), and a smooth aggregate measure of bin-wise mismatch in the boundary-limited regime where even a single empty bin causes $\mathcal{E}_\infty(\bm{\pi})\geq 1$ to saturate.

While \cref{prop:dual_bias} characterises the bias for piecewise-constant functions $f_h\in\mathcal{H}_h$, practical integrands $f$ vary continuously across $\Om$. Because every rule in $\mathcal{Q}_{\bm{\pi}}$ integrates any polynomial $v\in\mathcal{V}_p$ with zero error (\cref{prop:preserve_exactness}), only the non-polynomial remainder $g=f-v$ can contribute to the integration bias. Approximating $g$ by a constant on each bin of width $1/B$ separates the bias on a general Lipschitz integrand $f\in W^{1,\infty}(\Om)$ into a coarse-grained histogram error and a local intra-bin variation bound.

\begin{proposition}[Continuous-to-projected bias decomposition]
\label{prop:continuous_bias_bound}
Let $\mathcal{Q}_{\bm{\pi}}$ be exact on $\mathcal{V}_p$, and let $\mathcal{P}_h$ be a Cartesian partition of $\Om=[0,1]^d$ with $B$ bins per coordinate direction. Define the expected weight amplification $\bar{\kappa}(\bm{\pi})=\sum_{j=1}^n\pi_j\sum_{i=1}^q\abs{w_{i,j}}$ (so $\bar{\kappa}(\bm{\pi})=1$ for positive rules). Then, for every $f\in W^{1,\infty}(\Om)$,
\begin{equation}
    \abs{\E_{\bm{\pi}}[\mathcal{Q}_{\bm{\pi}}(f)]-I(f)}
    \leq
    \inf_{v\in\mathcal{V}_p}
    \left\{
        \mathcal{E}_1(\bm{\pi})\norm{f-v}_{L^\infty(\Om)}
        +
        \frac{\bar{\kappa}(\bm{\pi})+1}{2}\frac{\sqrt{d}}{B}\norm{\nabla(f-v)}_{L^\infty(\Om)}
    \right\}.
    \label{eq:unified_bias_bound}
\end{equation}
\end{proposition}

\begin{proof}
Let $v\in\mathcal{V}_p$ and set $g=f-v$. By \cref{prop:preserve_exactness}, $\E_{\bm{\pi}}[\mathcal{Q}_{\bm{\pi}}(f)]-I(f)=\E_{\bm{\pi}}[\mathcal{Q}_{\bm{\pi}}(g)]-I(g)$. Define $g_h\in\mathcal{H}_h$ on each bin $\Om_b$ as the midpoint value $\frac{1}{2}(\sup_{\Om_b}g+\inf_{\Om_b}g)$, so that $\norm{g_h}_{L^\infty(\Om)}\leq\norm{g}_{L^\infty(\Om)}$ and $\norm{g-g_h}_{L^\infty(\Om)}\leq\frac{1}{2}\max_b\operatorname{diam}(\Om_b)\norm{\nabla g}_{L^\infty(\Om)}=\frac{\sqrt{d}}{2B}\norm{\nabla g}_{L^\infty(\Om)}$. Splitting $g=g_h+(g-g_h)$ and applying \cref{prop:dual_bias} (with $r=\infty$) to $g_h$ together with $\abs{\E_{\bm{\pi}}[\mathcal{Q}_{\bm{\pi}}(g-g_h)]-I(g-g_h)}\leq(\bar{\kappa}(\bm{\pi})+1)\norm{g-g_h}_{L^\infty(\Om)}$ gives \cref{eq:unified_bias_bound}.
\end{proof}

\begin{remark}
Whilst the natural space for integrands is $L^1(\Omega)$, integral-based norms cannot be controlled by pointwise evaluations, so that the estimate $\abs{\E_{\bm{\pi}}[\mathcal{Q}_{\bm{\pi}}(g-g_h)]-I(g-g_h)}\leq(\bar{\kappa}(\bm{\pi})+1)\norm{g-g_h}_{L^\infty(\Om)}$ in the proof cannot be extended to $L^r$-type norms for $r<\infty$. We therefore assume Lipschitz integrands ($f\in W^{1,\infty}(\Om)$) in \cref{prop:continuous_bias_bound} to obtain tractable pointwise estimates.
\end{remark}

\Cref{prop:continuous_bias_bound} has three direct practical implications:
\begin{enumerate}
    \item \textbf{Role of polynomial exactness ($\mathcal{V}_p$):} The infimum over $v\in\mathcal{V}_p$ means that the smooth polynomial part of $f$ is integrated exactly and never contributes to the bias; both error terms act only on the non-polynomial remainder $f-v$.
    \item \textbf{Role of Stage-2 probability optimisation ($\mathcal{E}_\infty(\bm{\pi})$, $\mathcal{E}_2(\bm{\pi})$, and $\mathcal{E}_1(\bm{\pi})$):} Driving $\mathcal{E}_\infty(\bm{\pi})\to 0$ (and hence $\mathcal{E}_1(\bm{\pi})\leq\mathcal{E}_2(\bm{\pi})\leq\mathcal{E}_\infty(\bm{\pi})\to 0$) eliminates the first term in \cref{eq:unified_bias_bound}, removing all large-scale spatial bias at scales resolved by the histogram bins.
    \item \textbf{Role of bin resolution ($B$) and weight amplification ($\bar{\kappa}$):} Once the coarse-grained discrepancy is negligible, any residual bias comes solely from sub-bin variations of $f-v$ and decays as $\mathcal{O}(B^{-1})$ with the number of bins per direction, while signed rules with $\bar{\kappa}(\bm{\pi})>1$ amplify this sub-bin error by $(\bar{\kappa}(\bm{\pi})+1)/2$.
\end{enumerate}

\subsection{Training objective and convex simplex solver}
\label{sec:training_loss}

Although \cref{eq:linf_metric} is the main worst-case evaluation metric, we optimise the squared $L^2$ discrepancy
\begin{equation}
    \mathcal{L}_2(\bm{\pi})
    =
    \mathcal{E}_2(\bm{\pi})^2
    =
    \norm{
        W_h(\cdot;\bm{\pi})-1
    }_{L^2(\Om)}^2
    =
    \sum_{b=1}^{M}
    \abs{\Om_b}
    \left(
        \frac{m_b(\bm{\pi})}{\abs{\Om_b}}-1
    \right)^2.
    \label{eq:l2_training}
\end{equation}

For equal-volume bins ($\abs{\Om_b}=1/M$), minimising \cref{eq:l2_training} is equivalent, up to the constant factor $2M$, to solving the simplex-constrained least-squares problem
\begin{equation}
    \min_{\bm{\pi}\in\Delta_n}
    f(\bm{\pi})
    :=
    \frac{1}{2}
    \norm{
        A\bm{\pi}
        -
        \bm{b}
    }_2^2,
    \qquad
    \bm{b}=\frac{1}{M}\bm{1}.
    \label{eq:quadratic_program}
\end{equation}
Problem~\eqref{eq:quadratic_program} is a smooth convex quadratic program over the probability simplex. Unlike the non-smooth $L^\infty$ discrepancy, the squared $L^2$ objective has a continuous gradient $\nabla f(\bm{\pi})=A^\top(A\bm{\pi}-\bm{b})$, penalises a wider distribution of errors across distinct bins more strongly, and simultaneously controls $\mathcal{E}_1(\bm{\pi})$, $\mathcal{E}_2(\bm{\pi})$, and $\mathcal{E}_\infty(\bm{\pi})$ via the norm equivalence chain (since $\mathcal{E}_2(\bm{\pi})^2=2M f(\bm{\pi})$ and $\norm{A\bm{\pi}-\bm{b}}_\infty\leq\norm{A\bm{\pi}-\bm{b}}_2$):
\begin{equation}
    \mathcal{E}_1(\bm{\pi})
    \leq
    \mathcal{E}_2(\bm{\pi})
    \leq
    \mathcal{E}_\infty(\bm{\pi})
    \leq
    \sqrt{M}\,\mathcal{E}_2(\bm{\pi})
    =
    M\sqrt{2\,f(\bm{\pi})}.
    \label{eq:l2_controls_l1}
\end{equation}

Moreover, we can exploit the geometric symmetry of the rule pool constructed in Stage~1. Recall from \cref{sec:stage1} that the $n=S n_0$ candidate rules are formed by applying the $S$ reflections and rotations of the hypercube ($S=2$ in 1D, $S=8$ in 2D) to $n_0$ base rules. Because both the uniform grid $\mathcal{P}_h$ and the target vector $\bm{b}=\frac{1}{M}\bm{1}$ are completely symmetric under these $S$ transformations, there is no reason to assign different probabilities to the $S$ symmetric copies of the same base rule. Assigning equal probability $\pi_{r,s}=x_r/S$ ($s=1,\ldots,S$) to all $S$ symmetric copies of each base rule $r\in\{1,\ldots,n_0\}$ means that their contributions to each bin are averaged into the single $M\times n_0$ matrix
\begin{equation}
    \left(A_{\mathrm{sym}}\right)_{b,r}
    =
    \frac{1}{S}\sum_{s=1}^S A_{b,(r,s)},
    \qquad
    A_{\mathrm{sym}}\in\R^{M\times n_0}.
    \label{eq:A_sym}
\end{equation}
By convexity of $f$, this symmetric averaging never increases the objective $f$ or the discrepancies $\mathcal{E}_1$, $\mathcal{E}_2$, and $\mathcal{E}_\infty$, while reducing the number of optimisation variables $\bm{x}\in\Delta_{n_0}$ by a factor of $S$ ($2\times$ in 1D and $8\times$ in 2D) and guaranteeing an exactly symmetric expected distribution.

We solve \cref{eq:quadratic_program} using the FISTA algorithm~\cite{Beck2009} with adaptive step-size backtracking, gradient-based momentum restarts~\cite{odonoghue_adaptive_2015}, and exact $\mathcal{O}(n_0\log n_0)$ Euclidean projection $\Pi_{\Delta_{n_0}}$ onto the probability simplex~\cite{Condat2016}. The complete procedure is summarised in \autoref{alg:unbiasing}.

\begin{algorithm}[t]
\caption{Stage-2 probability optimisation via symmetry-reduced FISTA.}
\label{alg:unbiasing}
\begin{algorithmic}[1]
\Require Symmetric exact rules $\{Q_{r,s}\}$ ($r=1,\ldots,n_0$, $s=1,\ldots,S$), partition $\mathcal{P}_h=\{\Om_b\}_{b=1}^M$, tolerance $\varepsilon$.
\Ensure Optimal probabilities $\bm{\pi}^*\in\Delta_n$
\State Assemble symmetrised sparse bin-mass matrix $(A_{\mathrm{sym}})_{b,r}\gets\frac{1}{S}\sum_{s=1}^S\sum_{\bm{x}_{i,r,s}\in\Om_b}w_{i,r,s}$
\State Set $\bm{b}\gets\frac{1}{M}\bm{1}$, $\bm{x}^{(0)}=\bm{y}^{(0)}\gets\frac{1}{n_0}\bm{1}$, $t_0\gets 1$, $L\gets 1$
\For{$k=0,1,2,\ldots$}
    \State Compute gradient $\bm{g}^{(k)}\gets A_{\mathrm{sym}}^\top(A_{\mathrm{sym}}\bm{y}^{(k)}-\bm{b})$
    \State Backtrack $L$ until $f(\bm{x}^{(k+1)})\leq f(\bm{y}^{(k)})+\langle\bm{g}^{(k)},\bm{x}^{(k+1)}-\bm{y}^{(k)}\rangle+\frac{L}{2}\norm{\bm{x}^{(k+1)}-\bm{y}^{(k)}}_2^2$,\\\qquad\qquad\qquad where $\bm{x}^{(k+1)}=\Pi_{\Delta_{n_0}}(\bm{y}^{(k)}-\bm{g}^{(k)}/L)$
    \State Update Nesterov momentum $t_{k+1},\bm{y}^{(k+1)}$ with gradient restart if $\langle\bm{y}^{(k)}-\bm{x}^{(k+1)},\bm{x}^{(k+1)}-\bm{x}^{(k)}\rangle>0$
    \State Compute $\tilde{\bm{g}}\gets A_{\mathrm{sym}}^\top(A_{\mathrm{sym}}\bm{x}^{(k+1)}-\bm{b})$
    \If{$\langle\tilde{\bm{g}},\bm{x}^{(k+1)}\rangle-\min_r \tilde{g}_r\leq\varepsilon\max(1,f(\bm{x}^{(k+1)}))$}
        \State \textbf{break}
    \EndIf
\EndFor
\State Replicate $\bm{\pi}^*\gets\frac{1}{S}(\bm{x}^{(k+1)},\ldots,\bm{x}^{(k+1)})^\top\in\Delta_n$ across the $S$ symmetries
\State \Return $\bm{\pi}^*$
\end{algorithmic}
\end{algorithm}

\subsection{Probability concentration and estimator variance}
\label{sec:prob_concentration}

The probability optimisation controls the expected weight distribution but does not directly minimise the variance of the stochastic estimator. A solution concentrated on a small number of rules may exhibit low bias and comparatively high variance. Starting FISTA from the uniform distribution $\bm{x}^{(0)}=\frac{1}{n_0}\bm{1}$ is advantageous in this respect, as the iterates remain spread across many candidate rules rather than collapsing onto a minimal set of vertices of $\Delta_n$. To quantify probability concentration, we report the effective ensemble size
\begin{equation}
    n_{\mathrm{eff}}
    =
    \frac{1}{\sum_{j=1}^n\pi_j^2},
    \label{eq:effective_ensemble}
\end{equation}
together with the number of active rules above the numerical threshold $\varepsilon=10^{-12}$,
\begin{equation}
    n_{\mathrm{act}}
    =
    \#\{j:\pi_j>\varepsilon\},
    \label{eq:active_rules}
\end{equation}
and the maximum selection probability $\max\pi_j$.

\subsection{Effect of histogram resolution}
\label{sec:hist_resolution}

As shown in \cref{prop:continuous_bias_bound}, the partition resolution $B$ determines the spatial scale at which the expected weight distribution is matched. A small loss on a coarse partition controls functions that are nearly constant on bins of width $1/B$, whereas functions oscillating at wavelengths comparable to or smaller than the bin width $1/B$ experience an $\mathcal{O}(\norm{\nabla f}_{L^\infty}/B)$ intra-bin residual. Increasing $B$ tightens this bound, but the total number of histogram bins grows as $M=B^d$. To verify that the optimised ensembles generalise beyond the specific grid used during Stage~2, we evaluate them in \cref{sec:frequency_validation} both on finer and half-bin shifted partitions and on trigonometric functions $\cos(2\pi kx)$ of increasing spatial frequency $k$ (whose wavelength $1/k$ directly probes spatial scales relative to the bin width $1/B$).

%%%%%%%%%%%%%%%%%%%%%%%%%%%%%%%%%%%%%%%%%%%%%%%%%%%%%%%%%%%%%%%%%%%%%%%%%%%%%%%
\section{Weight constraints, reference constructions, and point-budget scaling}
\label{sec:baselines}
%%%%%%%%%%%%%%%%%%%%%%%%%%%%%%%%%%%%%%%%%%%%%%%%%%%%%%%%%%%%%%%%%%%%%%%%%%%%%%%

\subsection{Positive and signed weights}
\label{sec:weight_sign}

Allowing signed weights ($w_i\in\R$) enlarges the solution set of the polynomial exactness equations~\eqref{eq:moment_conditions} and permits rules whose positive and negative weights cancel inside or across histogram bins. However, even if the ensemble average matches the target histogram, individual rules with large positive and negative weights can introduce severe numerical and optimisation instabilities.

To quantify the magnitude of sign cancellation in a deterministic rule $Q_j=\{(\bm{x}_{i,j},w_{i,j})\}_{i=1}^q$, we define its weight amplification factor (or Lebesgue constant)
\begin{equation}
    \kappa(Q_j)
    =
    \sum_{i=1}^q\abs{w_{i,j}}.
    \label{eq:weight_amplification}
\end{equation}
Since $\sum_{i=1}^q w_{i,j}=1$, a rule has strictly positive weights if and only if $\kappa(Q_j)=1$, whereas any rule with negative weights satisfies $\kappa(Q_j)=1+2\sum_{w_{i,j}<0}\abs{w_{i,j}}>1$. Every realisation obeys the worst-case bound
\begin{equation}
    \abs{Q_j(f)}
    \leq
    \kappa(Q_j)\norm{f}_{L^\infty(\Om)}.
    \label{eq:quadrature_stability}
\end{equation}

In practice, $\kappa(Q_j)$ directly governs three properties that are critical in variational PDE solvers:
\begin{enumerate}
    \item \textbf{Preservation of integrand non-negativity:} When $w_{i,j}>0$ ($\kappa(Q_j)=1$), non-negative integrands such as squared norms $\abs{\nabla u}^2\geq 0$ are guaranteed to have non-negative discrete integrals in every single step. When negative weights are present ($\kappa(Q_j)>1$), a neural network can place sharp gradients at nodes with $w_{i,j}<0$, driving the discrete energy arbitrarily negative and destabilising training.
    \item \textbf{Sample-to-sample gradient variance:} Subtracting large positive and negative evaluations $w_{i,j}f(\bm{x}_{i,j})$ inflates the variance $\V_{\bm{\pi}}[\mathcal{Q}_{\bm{\pi}}(f)]$ across sampled rules and amplifies unresolved sub-bin errors by $(\bar{\kappa}(\bm{\pi})+1)/2$ in \cref{prop:continuous_bias_bound}.
    \item \textbf{Stage-1 spatial regularisation:} As shown in \cref{sec:results_sign}, leaving weights unconstrained during Stage-1 gradient descent allows the optimiser to satisfy the exactness equations by increasing sign cancellation among interior nodes rather than moving nodes toward the boundary of $\Om$.
\end{enumerate}
For signed ensembles, we therefore report both the probability-weighted mean amplification $\bar{\kappa}(\bm{\pi})=\sum_{j=1}^n\pi_j\kappa(Q_j)$ and the worst-case active amplification $\kappa_{\max}=\max_{j:\,\pi_j>\varepsilon}\kappa(Q_j)$.

\subsection{Generic interpolatory construction}
\label{sec:generic_interp}

A direct random construction provides a theoretical baseline for the number of quadrature points required for polynomial exactness when signed weights are permitted.

\begin{proposition}[Generic polynomial interpolation]
\label{prop:generic_interpolation}
Let $\mathcal{V}\subset\mathbb{P}(\Om)$ be a $K$-dimensional polynomial space with basis $\{\phi_k\}_{k=1}^K$, and assume that it admits an unisolvent set of $K$ nodes. Let $\bm{X}_1,\ldots,\bm{X}_K$ be sampled independently from a distribution that is absolutely continuous with respect to the Lebesgue measure. Then, with probability one, there exists a unique vector $\bm{w}\in\R^K$ such that
\begin{equation}
    \sum_{i=1}^K w_i\phi(\bm{X}_i)
    =
    \int_\Om\phi(\bm{x})\dx
    \qquad
    \text{for every }\phi\in\mathcal{V}.
    \label{eq:generic_exactness}
\end{equation}
The weights are not, in general, non-negative.
\end{proposition}

\begin{proof}
Let $V$ be the generalised Vandermonde matrix with entries $V_{k,i}=\phi_k(\bm{X}_i)$. By the unisolvency assumption, its determinant is not identically zero as a polynomial of the node coordinates. Its zero set has measure zero, so $V$ is non-singular with probability one and the weights are uniquely determined by $V\bm{w}=\bm{m}$, where $m_k=\int_\Om\phi_k(\bm{x})\dx$. The linear system does not impose a positivity condition on $\bm{w}$.
\end{proof}

For the tensor-product space with coordinate degree at most $p$, $K=(p+1)^d$; for total-degree polynomials, $K=\binom{p+d}{d}$; and for two-dimensional trunk spaces of degree $p\geq 2$~\cite{Arnold2011,Teijeiro2025},
\begin{equation}
    K
    =
    \dim(\mathcal{V}_p)
    =
    \frac{(p+1)(p+2)}{2}+2.
    \label{eq:trunk_cardinality}
\end{equation}
Although \cref{prop:generic_interpolation} guarantees that $K$ random points suffice almost surely to construct an exact signed rule, random node configurations frequently cluster, making the Vandermonde matrix $V$ ill-conditioned and producing severe weight amplification $\kappa(Q)$. \autoref{tab:vandermonde_baseline} quantifies this effect over $1000$ independent uniform draws of $K$ points in $[0,1]^d$: the probability of obtaining strictly positive weights drops to zero for $p\geq 11$ in 1D and for all tested 2D trunk spaces, while the median and $95$th-percentile amplification factors $\kappa(Q)$ reach $10^2$ to $10^7$, rendering such rules unusable in practice. By contrast, Tchakaloff's theorem~\cite{Tchakaloff1957,Bayer2006} guarantees the existence of a positive-weight rule with at most $K$ nodes, but does not provide a constructive mechanism for generating diverse ensembles with uniform spatial coverage.

\begin{table}[t]
\centering
\caption{Generic random-node interpolatory baseline (\cref{prop:generic_interpolation}) over $1000$ independent uniform draws of $K=\dim(\mathcal{V}_p)$ nodes in $[0,1]^d$: fraction of rules with strictly positive weights, median Vandermonde condition number $\operatorname{cond}_2(V)$, and median and $95$th-percentile weight amplification $\kappa(Q)=\sum_{i=1}^K\abs{w_i}$.}
\label{tab:vandermonde_baseline}
\footnotesize
\begin{tabular}{llrrrrr}
\toprule
Space & $p$ & $K$ & $\Prob(\bm{w}>0)$ & $\operatorname{cond}_2(V)_{\mathrm{med}}$ & $\kappa_{\mathrm{med}}$ & $\kappa_{95\%}$ \\
\midrule
1D polynomial $\mathbb{P}_p([0,1])$ & 3  & 4  & $0.091$ & $1.47\times 10^2$ & $9.58$    & $6.19\times 10^2$ \\
1D polynomial $\mathbb{P}_p([0,1])$ & 5  & 6  & $0.019$ & $1.70\times 10^3$ & $44.81$   & $1.31\times 10^4$ \\
1D polynomial $\mathbb{P}_p([0,1])$ & 7  & 8  & $0.004$ & $2.02\times 10^4$ & $259.88$  & $1.54\times 10^5$ \\
1D polynomial $\mathbb{P}_p([0,1])$ & 9  & 10 & $0.002$ & $2.46\times 10^5$ & $1739.73$ & $2.31\times 10^6$ \\
1D polynomial $\mathbb{P}_p([0,1])$ & 11 & 12 & $\mathbf{0.000}$ & $2.16\times 10^6$ & $9464.16$ & $3.61\times 10^7$ \\
\addlinespace
2D trunk space $\mathcal{V}_p([0,1]^2)$ & 3 & 12 & $\mathbf{0.000}$ & $1.08\times 10^3$ & $21.14$  & $4.94\times 10^2$ \\
2D trunk space $\mathcal{V}_p([0,1]^2)$ & 5 & 23 & $\mathbf{0.000}$ & $1.54\times 10^4$ & $80.37$  & $1.37\times 10^3$ \\
2D trunk space $\mathcal{V}_p([0,1]^2)$ & 7 & 38 & $\mathbf{0.000}$ & $1.69\times 10^5$ & $381.53$ & $9.42\times 10^3$ \\
\bottomrule
\end{tabular}
\end{table}

\subsection{Point-budget scaling and the positivity barrier}
\label{sec:point_scaling}

A central practical question is how many quadrature points $q$ are required for a given space $\mathcal{V}_p$ of dimension $K=\dim(\mathcal{V}_p)$ to achieve coarse-grained bias control. Each $q$-point rule in $\R^d$ has $(d+1)q$ degrees of freedom ($d$ coordinates and one weight per point) constrained by $K$ exactness equations~\eqref{eq:moment_conditions}. Parameter counting yields the algebraic minimum
\begin{equation}
    q_{\min}
    =
    \left\lceil\frac{K}{d+1}\right\rceil,
    \label{eq:q_min}
\end{equation}
at which the solution manifold has generic dimension $d_{\mathrm{free}}(p,q)=(d+1)q-K\approx 0$ and the rules remain locked near classical Gaussian configurations.

When $q>q_{\min}$ and positive weights ($w_i>0$) are enforced, spatial coverage near the boundary of $\Om$ is further restricted by classical moment-cone inequalities~\cite{ryuExtensionsGaussQuadrature2015}, requiring sufficient boundary clustering to prevent negative quadrature weights. For any polynomial $P\in\mathcal{V}_p$ that is non-negative on $\Om$, exactness and positivity imply that the mass $A_{b,j}$ assigned to bin $\Om_b$ by any positive rule $Q_j$ obeys the Markov--Stieltjes bound
\begin{equation}
    A_{b,j}
    =
    \sum_{\bm{x}_{i,j}\in\Om_b}w_{i,j}
    \leq
    \inf_{\substack{P\in\mathcal{V}_p\\ P\geq 0\text{ on }\Om\\ P\geq 1\text{ on }\Om_b}}
    \int_\Om P(\bm{x})\dx.
    \label{eq:christoffel_bound}
\end{equation}
Near the boundary and corners of $[0,1]^d$, this upper bound scales as $\mathcal{O}(p^{-2d})$, so placing a point in a boundary or corner bin forces its weight to be small and tightly constrains the remaining $q-1$ points to match all $K$ moments. Consequently, as $q$ increases above $q_{\min}$, the Stage-2 minimum discrepancy $\mathcal{E}_2(\bm{\pi}^*)$ for positive-weight rules exhibits two distinct regimes:
\begin{enumerate}
    \item \textbf{Boundary-limited regime ($q_{\min}\leq q<q_*$):} The uniform bin vector $\bm{b}=\frac{1}{M}\bm{1}$ lies outside the convex hull $\operatorname{conv}(A)$ because boundary and corner bins cannot be fully populated. Each additional point adds $d+1$ degrees of freedom to the exactness manifold and relaxes the inter-point coupling, causing the projected $L^2$ discrepancy~\eqref{eq:l2_metric} to decay exponentially:
    \begin{equation}
        \mathcal{E}_2(\bm{\pi}^*)
        \approx
        c_p\exp(-\alpha_p q).
        \label{eq:exp_decay_law}
    \end{equation}
    \item \textbf{Feasible regime ($q\geq q_*$):} Once $q$ reaches a critical coverage threshold $q_*$, all $M$ histogram bins (including the extreme corners in 2D) are adequately populated and $\bm{b}$ enters $\operatorname{conv}(A)$, causing $\mathcal{E}_2(\bm{\pi}^*)$ and $\mathcal{E}_\infty(\bm{\pi}^*)$ to drop abruptly by several orders of magnitude to the solver tolerance ($\mathcal{E}_2 < 3\times 10^{-7}$ and $\mathcal{E}_\infty < 9\times 10^{-7}$).
\end{enumerate}

%%%%%%%%%%%%%%%%%%%%%%%%%%%%%%%%%%%%%%%%%%%%%%%%%%%%%%%%%%%%%%%%%%%%%%%%%%%%%%%
\section{Numerical results}
\label{sec:results}
%%%%%%%%%%%%%%%%%%%%%%%%%%%%%%%%%%%%%%%%%%%%%%%%%%%%%%%%%%%%%%%%%%%%%%%%%%%%%%%

\subsection{Implementation and experimental protocol}
\label{sec:implementation}

The candidate rule pools in Stage~1 are generated using Python and JAX~\cite{jax2018github} in 64-bit floating-point arithmetic (\texttt{jax\_enable\_x64}), following the procedure in~\cite{Teijeiro2025}. Automatic differentiation~\cite{griewank2008} is used to optimise the coordinates and weights in Stage~1, retaining only rules whose exactness residual norm satisfies $\mathcal{L}_{\mathrm{exact}} < 10^{-22}$ in 1D and $\mathcal{L}_{\mathrm{exact}} < 10^{-16}$ in 2D. Unless otherwise indicated, the reference domain is $\Om=[0,1]^d$ and the training partition uses $B=67$ equal bins per coordinate direction ($M=67$ in 1D and $M=67^2=4489$ in 2D). The choice $B=67$ provides a fine spatial resolution (bin width $1/67\approx 1.5\%$ of the domain length) while being an odd prime, which places a central bin symmetrically across $x=1/2$ and avoids harmonic aliasing with low-order Gaussian nodes; the effect of varying $B$ is analysed in \cref{sec:frequency_validation}.

Stage~2 is solved in 64-bit floating-point arithmetic using the symmetry-reduced FISTA procedure of \autoref{alg:unbiasing} with a consolidated numerical tolerance $\varepsilon=10^{-12}$ (used both as the stopping tolerance in \autoref{alg:unbiasing} and as the active-rule threshold in \cref{eq:active_rules}). The source code for rule generation and probability optimisation, an interactive notebook, and representative 1D and 2D rule ensembles (together with a script to reproduce all configurations) are publicly available at \url{https://github.com/Mathmode/biased-controlled-quadrature}.

We denote by $n=S n_0$ the symmetrised rule-pool size, by $n_{\mathrm{act}}=\#\{j:\pi_j>\varepsilon\}$ the number of active rules, and by $n_{\mathrm{eff}}=(\sum_j\pi_j^2)^{-1}$ the effective ensemble size. For every configuration, we report:
\begin{enumerate}
    \item the exactness residual on the target polynomial or trunk space;
    \item the projected $L^2$ discrepancy prior to Stage~2 ($\mathcal{E}_{2,\mathrm{unif}}$, for $\pi_j=1/n$) and after Stage~2 ($\mathcal{E}_2$), together with the $L^\infty$ discrepancy $\mathcal{E}_\infty$ (noting from \cref{eq:l2_controls_l1} that $\mathcal{E}_1\leq\mathcal{E}_2\leq\mathcal{E}_\infty$);
    \item the active rule count $n_{\mathrm{act}}$ and weight amplification factors ($\bar{\kappa}$, $\kappa_{\max}$), with full concentration diagnostics ($n_{\mathrm{eff}}$, $\max\pi_j$) compiled in \cref{app:full_tables};
    \item the out-of-partition and frequency-response generalisation on held-out partitions and oscillatory test functions.
\end{enumerate}

\subsection{One-dimensional rules}
\label{sec:results_1d}

\begin{figure}[t]
    \centering
    \includegraphics[width=\linewidth]{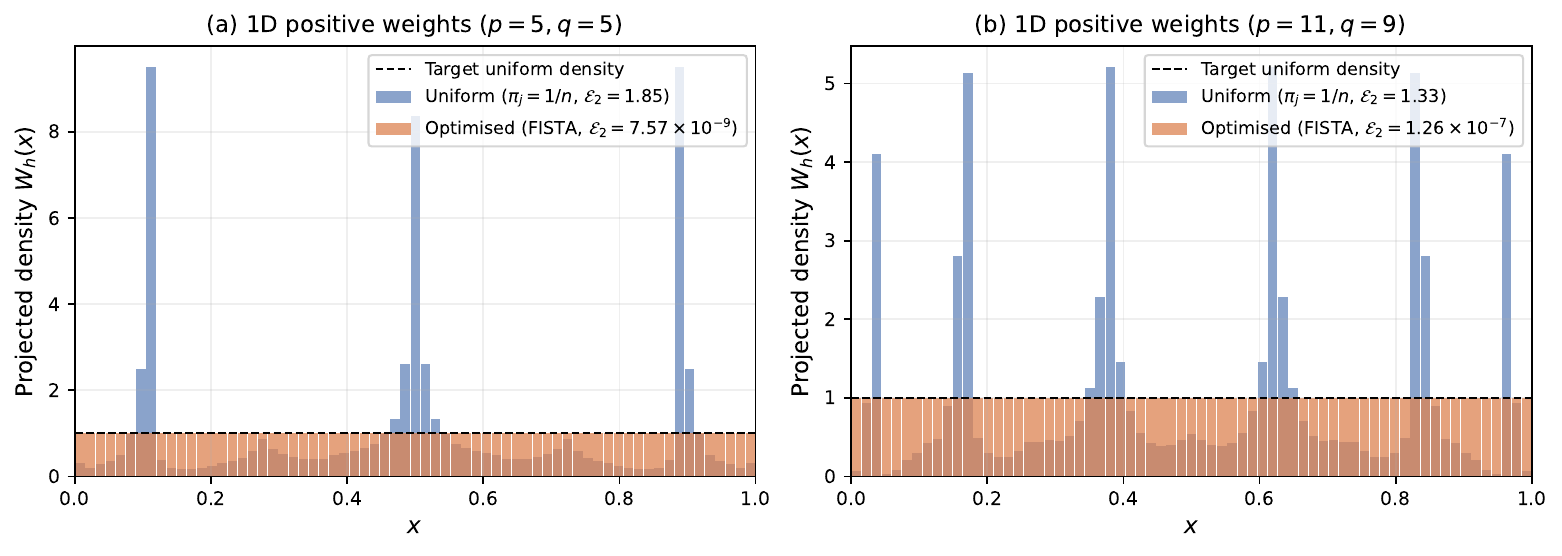}
    \caption{Projected expected density $W_h(x)$ on $B=67$ bins in $\Om=[0,1]$ before ($\pi_j=1/n$, blue) and after (FISTA $\bm{\pi}^*$, orange) Stage-2 probability optimisation for two positive-weight 1D ensembles ($n=20{,}000$): (a) $p=5, q=5$ ($\mathcal{E}_2$ reduced from $1.85$ to $7.57\times 10^{-9}$) and (b) $p=11, q=9$ ($\mathcal{E}_2$ reduced from $1.33$ to $1.26\times 10^{-7}$).}
    \label{fig:1d_hist_comparison}
\end{figure}

We first consider $\Om=[0,1]$ and odd polynomial exactness orders $p\in\{3,5,7,9,11\}$ ($K=p+1$). For each configuration, Stage-1 rules containing exact zero weights are discarded so that every rule is genuinely a $q$-point rule, and $n_0=10{,}000$ base rules are retained and augmented by reflection symmetry ($S=2$), yielding a uniform candidate pool size $n=20{,}000$ across all configurations. As shown in \autoref{fig:1d_hist_comparison}, the initial ensembles with uniform probabilities $\pi_j=1/n$ exhibit a strongly non-uniform projected density $W_h(x)$, with pronounced peaks at the classical Gauss--Legendre nodes ($\mathcal{E}_{2,\mathrm{unif}}\in[0.94,2.30]$). Optimising the rule probabilities via \autoref{alg:unbiasing} flattens $W_h(x)$ onto the unit uniform density across the entire interval while preserving exactness of every constituent rule.

\begin{table}[t]
\centering
\caption{Summary of representative one-dimensional stochastic quadrature ensembles on $\Om=[0,1]$ ($B=67$ bins, $n=20{,}000$ candidate rules per pool, $K=p+1$) optimised via symmetry-reduced FISTA (\autoref{alg:unbiasing}), alongside the Stage-1 Yogi optimiser ($\mathcal{E}_{2,\mathrm{Yogi}}$). For positive rules ($+$), $\bar{\kappa}=1$; for signed rules ($-$), $\bar{\kappa}$ is shown in parentheses. Entries in bold mark feasible ensembles ($\mathcal{E}_2,\mathcal{E}_\infty<10^{-6}$). The complete 20-ensemble characterisation is provided in \autoref{tab:1D_rules_full} (\cref{app:full_tables}).}
\label{tab:1D_rules}
\footnotesize
\setlength{\tabcolsep}{5.5pt}
\begin{tabular}{rrcrrrrr}
\toprule
$p$ & $q$ & Sign ($\bar{\kappa}$) & $n_{\mathrm{act}}$ & $\mathcal{E}_{2,\mathrm{unif}}$ & $\mathcal{E}_2$ & $\mathcal{E}_\infty$ & $\mathcal{E}_{2,\mathrm{Yogi}}$ \\
\midrule
 3 &  3 & $-$ ($1.20$) &  6342 & $2.30$ & $\mathbf{4.11\times 10^{-10}}$ & $\mathbf{8.74\times 10^{-10}}$ & $2.01\times 10^{-4}$ \\
 3 &  4 & $+$          & 13984 & $1.54$ & $\mathbf{2.69\times 10^{-10}}$ & $\mathbf{5.61\times 10^{-10}}$ & $2.25\times 10^{-4}$ \\
\addlinespace
 5 &  4 & $-$ ($1.23$) &   232 & $2.29$ & $3.35\times 10^{-2}$ & $1.05\times 10^{-1}$ & $4.24\times 10^{-2}$ \\
 5 &  5 & $+$          &  6460 & $1.85$ & $\mathbf{7.57\times 10^{-9}}$ & $\mathbf{1.20\times 10^{-8}}$ & $6.88\times 10^{-4}$ \\
\addlinespace
 7 &  6 & $+$          &   700 & $1.73$ & $\mathbf{5.08\times 10^{-9}}$ & $\mathbf{1.02\times 10^{-8}}$ & $2.25\times 10^{-3}$ \\
 7 &  7 & $+$          & 10684 & $1.35$ & $\mathbf{1.40\times 10^{-9}}$ & $\mathbf{2.33\times 10^{-9}}$ & $7.66\times 10^{-4}$ \\
\addlinespace
 9 &  7 & $-$ ($2.12$) &  7326 & $2.25$ & $\mathbf{7.22\times 10^{-11}}$ & $\mathbf{3.92\times 10^{-10}}$ & $1.33\times 10^{-4}$ \\
 9 &  7 & $+$          &    62 & $1.63$ & $2.15\times 10^{-2}$ & $7.07\times 10^{-2}$ & $2.66\times 10^{-2}$ \\
 9 &  8 & $+$          &  7028 & $1.29$ & $\mathbf{2.29\times 10^{-7}}$ & $\mathbf{3.82\times 10^{-7}}$ & $1.58\times 10^{-3}$ \\
\addlinespace
11 &  8 & $+$          &    60 & $1.60$ & $3.10\times 10^{-2}$ & $1.28\times 10^{-1}$ & $3.45\times 10^{-2}$ \\
11 &  9 & $+$          &   878 & $1.33$ & $\mathbf{1.26\times 10^{-7}}$ & $\mathbf{2.78\times 10^{-7}}$ & $2.52\times 10^{-3}$ \\
11 & 11 & $+$          &  5406 & $0.94$ & $\mathbf{3.52\times 10^{-10}}$ & $\mathbf{8.38\times 10^{-10}}$ & $6.55\times 10^{-4}$ \\
\bottomrule
\end{tabular}
\end{table}

\autoref{tab:1D_rules} summarises representative one-dimensional ensembles across $p\in\{3,5,7,9,11\}$ at the uniform pool size $n=20{,}000$ (complete results for all 20 ensembles are reported in \autoref{tab:1D_rules_full}). Three structural phenomena outlined in \cref{sec:point_scaling} are immediately visible:
\begin{enumerate}
    \item \textbf{Feasibility transition at $q_*$:} Positive-weight ensembles crossing the threshold $q_*\approx\lceil\frac{3}{4}(p+1)\rceil$ ($q=4$ for $p=3$, $q=5$ for $p=5$, $q=6$ for $p=7$, $q=8$ for $p=9$, and $q=9$ for $p=11$) transition abruptly into the feasible regime $\bm{b}\in\operatorname{conv}(A)$, reaching discrepancies $\mathcal{E}_2\in[2.7\times 10^{-10},\,2.3\times 10^{-7}]$ and $\mathcal{E}_\infty\in[5.6\times 10^{-10},\,3.8\times 10^{-7}]$ (well below the $\mathcal{E}_\infty<1$ continuum coercivity condition of \cref{propDRMStability}). Below $q_*$ (e.g., $p=9, q=7$ and $p=11, q=8$ with positive weights), only $\sim 60$ rules remain active and $\mathcal{E}_\infty\approx 0.07\text{--}0.13$.
    \item \textbf{Comparison with the Stage-1 Yogi optimiser:} In our initial experiments (column $\mathcal{E}_{2,\mathrm{Yogi}}$), we reused the exact same Yogi~\cite{NEURIPS18_adaptive} optimiser employed in Stage~1 to optimise the rule probabilities in Stage~2, enforcing simplex normalisation via the rational reparameterisation $\pi_j(\bm{\theta})=\theta_j/\sum_{\ell=1}^n\theta_\ell$ with $\theta_j\geq 0$ and a constant step size. Because this reparameterisation makes the objective non-convex and scale-invariant in $\bm{\theta}$ without exact Euclidean simplex projection, Yogi stalled around $\mathcal{E}_2\sim 2\times 10^{-4}\text{--}2.5\times 10^{-3}$ on feasible positive pools. Solving the convex problem~\eqref{eq:quadratic_program} directly over $\Delta_n$ via FISTA (\autoref{alg:unbiasing}) reduces $\mathcal{E}_2$ by four to six orders of magnitude while maintaining large effective ensemble sizes ($n_{\mathrm{eff}}>800$ for $q\geq p$; see \autoref{tab:1D_rules_full}).
    \item \textbf{Increasing $q$ within the feasible regime:} Once $q\geq q_*$, increasing $q$ further ($q=5,6,7$ for $p=5$; $q=6,7,8$ for $p=7$; $q=9,10,11$ for $p=11$ in \autoref{tab:1D_rules_full}) monotonically increases $n_{\mathrm{eff}}$ and reduces $\max\pi_j$, spreading the probability mass more evenly across the pool.
\end{enumerate}

\subsection{Two-dimensional trunk-space rules}
\label{sec:results_2d}

We next consider $\Om=[0,1]^2$ and the two-dimensional trunk spaces $\mathcal{V}_p$ of degrees $p\in\{3,5,7\}$, which have dimensions $K\in\{12,23,38\}$ (\cref{eq:trunk_cardinality}) and algebraic minimum point counts $q_{\min}=\lceil K/3\rceil\in\{4,8,13\}$ (\cref{eq:q_min}). Each Stage-1 pool consists of $n_0=50{,}000$ base rules symmetrised under the $S=8$ dihedral group of the square ($n=400{,}000$ candidate rules), matched against a Cartesian grid of $B=67$ bins per coordinate direction ($M=67^2=4489$ total bins).

\begin{figure}[t]
    \centering
    \includegraphics[width=\linewidth]{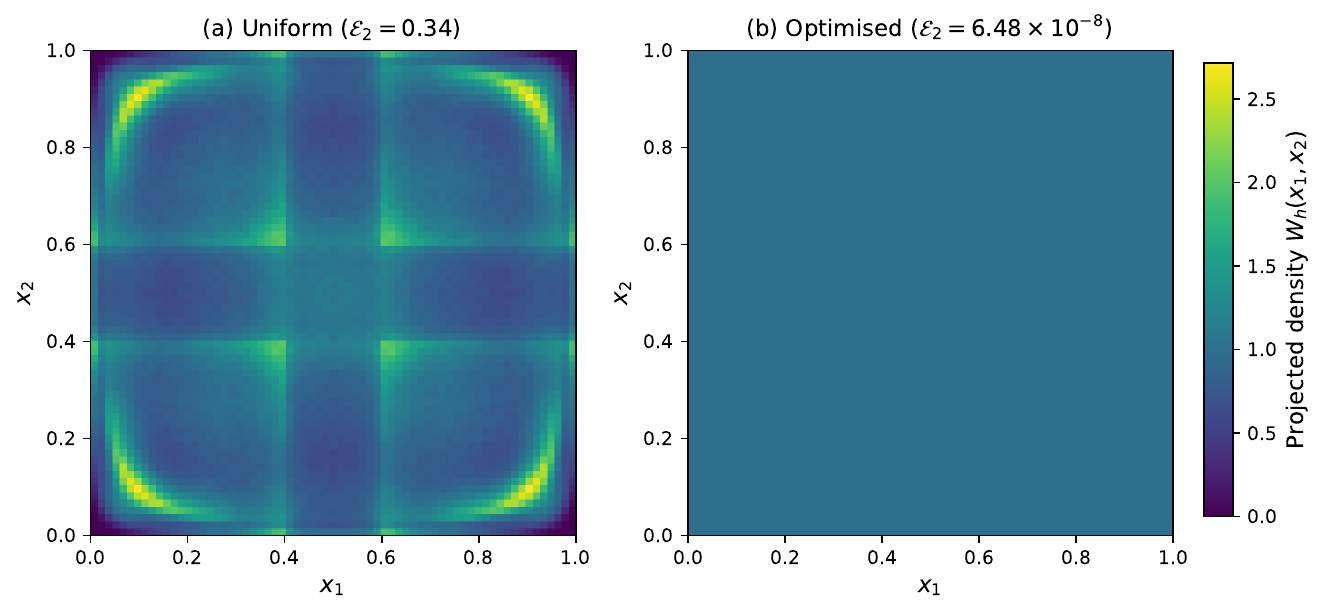}
    \caption{Projected expected density $W_h(x_1,x_2)$ on $M=67^2=4489$ bins for the two-dimensional trunk-space ensemble with $p=5$, $q=25$, and strictly positive weights ($n=400{,}000$): (a) uniform probabilities $\pi_j=1/n$ ($\mathcal{E}_2=0.34$) and (b) FISTA-optimised probabilities $\bm{\pi}^*$ ($\mathcal{E}_2=6.48\times 10^{-8}$). Both panels share the same colour scale.}
    \label{fig:2d_density_heatmaps}
\end{figure}

\begin{figure}[t]
    \centering
    \includegraphics[width=\linewidth]{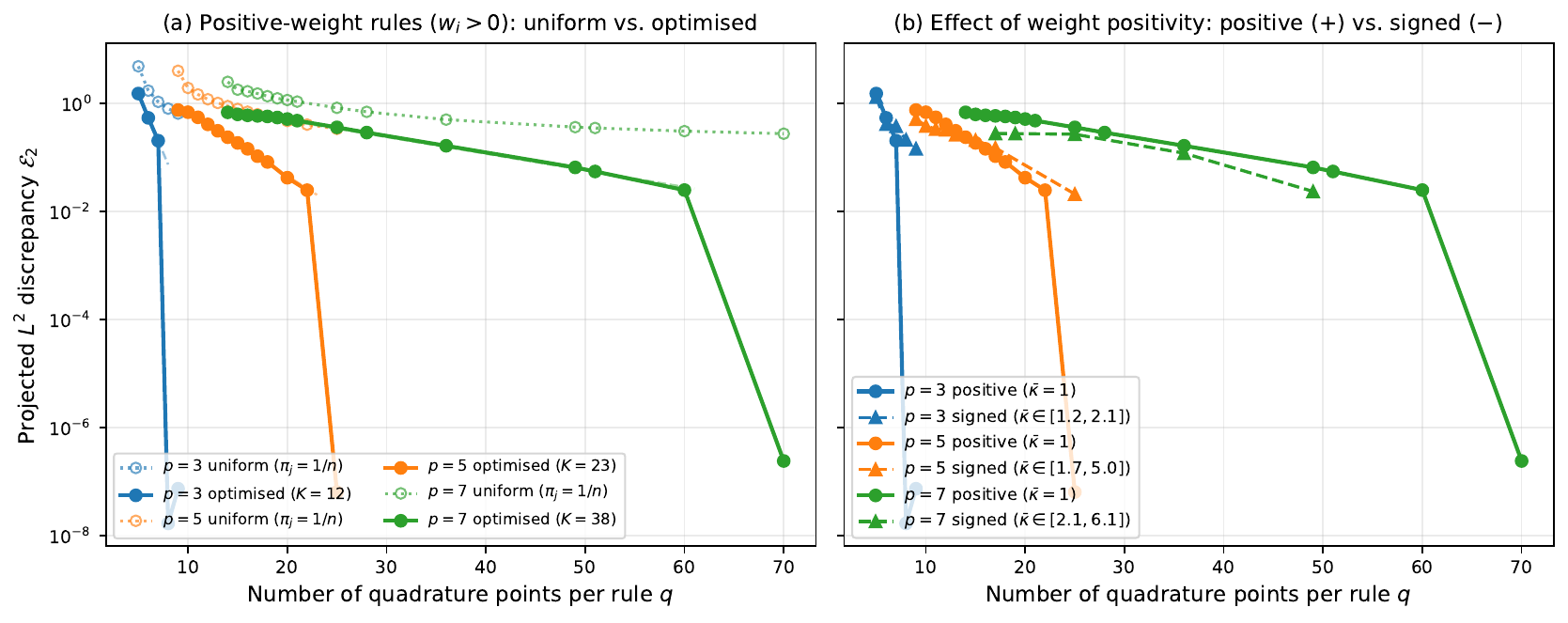}
    \caption{Projected $L^2$ discrepancy $\mathcal{E}_2$ in two-dimensional trunk spaces ($B=67$, $M=4489$ bins) as a function of the number of points $q$ for $p\in\{3,5,7\}$: (a) positive-weight rules ($w_i>0$), comparing uniform probabilities ($\pi_j=1/n$, dotted) against FISTA-optimised probabilities ($\bm{\pi}^*$, solid) and exponential fits $\mathcal{E}_2\approx c_p\exp(-\alpha_p q)$ (dashed) prior to the full-coverage transition; (b) comparison of FISTA-optimised positive-weight rules ($w_i>0$, solid circles) and signed-weight rules ($w_i\in\R$, dashed triangles), together with the range of mean weight amplification $\bar{\kappa}(\bm{\pi}^*)$.}
    \label{fig:2d_l1_vs_q}
\end{figure}

\begin{table}[t]
\centering
\caption{Summary of representative two-dimensional positive-weight ($w_i>0$, $\bar{\kappa}=1$) trunk-space ensembles on $\Om=[0,1]^2$ ($B=67$, $M=4489$ bins, $n=400{,}000$ candidate rules, $K\in\{12,23,38\}$ for $p\in\{3,5,7\}$) optimised via symmetry-reduced FISTA (\autoref{alg:unbiasing}). Entries in bold mark feasible ensembles ($\mathcal{E}_2,\mathcal{E}_\infty<10^{-6}$). The complete 33-ensemble table is given in \autoref{tab:2D_rules_full} (\cref{app:full_tables}).}
\label{tab:2D_rules}
\footnotesize
\setlength{\tabcolsep}{5.5pt}
\begin{tabular}{rrrrrrr}
\toprule
$p$ & $q$ & $n_{\mathrm{act}}$ & $\mathcal{E}_{2,\mathrm{unif}}$ & $\mathcal{E}_2$ & $\mathcal{E}_\infty$ & $\mathcal{E}_{2,\mathrm{Yogi}}$ \\
\midrule
3 &  5 &   2520 & $4.88$ & $1.53\times 10^{0}$ & $6.89\times 10^{0}$ & $1.53\times 10^{0}$ \\
3 &  7 &   4224 & $1.07$ & $2.05\times 10^{-1}$ & $1.00\times 10^{0}$ & $2.06\times 10^{-1}$ \\
3 &  8 &  49144 & $0.81$ & $\mathbf{1.70\times 10^{-8}}$ & $\mathbf{1.61\times 10^{-7}}$ & $1.06\times 10^{-2}$ \\
3 &  9 & 206784 & $0.65$ & $\mathbf{7.45\times 10^{-8}}$ & $\mathbf{2.44\times 10^{-7}}$ & $1.24\times 10^{-3}$ \\
\addlinespace
5 &  9 &   2264 & $4.03$ & $7.58\times 10^{-1}$ & $2.30\times 10^{0}$ & $7.58\times 10^{-1}$ \\
5 & 15 &   4264 & $0.79$ & $1.87\times 10^{-1}$ & $9.26\times 10^{-1}$ & $1.87\times 10^{-1}$ \\
5 & 22 &   4616 & $0.41$ & $2.49\times 10^{-2}$ & $3.93\times 10^{-1}$ & --- \\
5 & 25 & 340320 & $0.34$ & $\mathbf{6.48\times 10^{-8}}$ & $\mathbf{2.92\times 10^{-7}}$ & $1.27\times 10^{-2}$ \\
\addlinespace
7 & 14 &   2184 & $2.51$ & $6.87\times 10^{-1}$ & $2.60\times 10^{0}$ & $6.87\times 10^{-1}$ \\
7 & 36 &   4168 & $0.50$ & $1.65\times 10^{-1}$ & $1.00\times 10^{0}$ & $1.66\times 10^{-1}$ \\
7 & 60 &   4568 & $0.31$ & $2.50\times 10^{-2}$ & $5.14\times 10^{-1}$ & --- \\
7 & 70 &  28008 & $0.28$ & $\mathbf{2.43\times 10^{-7}}$ & $\mathbf{8.49\times 10^{-7}}$ & --- \\
\bottomrule
\end{tabular}
\end{table}

\autoref{fig:2d_density_heatmaps} illustrates the two-dimensional projected density $W_h(x_1,x_2)$ before and after Stage~2 for $p=5, q=25$: the concentric rings of high density around deterministic Gaussian nodes are eliminated, reducing $\mathcal{E}_2$ from $0.34$ to $6.48\times 10^{-8}$ (compared with $1.27\times 10^{-2}$ for the Stage-1 Yogi optimiser).

\autoref{tab:2D_rules} (with all 33 ensembles in \autoref{tab:2D_rules_full}) and \autoref{fig:2d_l1_vs_q}a confirm the two-regime behaviour analysed in \cref{sec:point_scaling} across all three polynomial orders $p\in\{3,5,7\}$:
\begin{enumerate}
    \item \textbf{Exponential decay in the boundary-limited regime ($q_{\min}\leq q<q_*$):} When $q<q_*$, near-boundary and corner bins of the $67\times 67$ grid cannot be fully populated by positive rules because of the Markov--Stieltjes bound~\eqref{eq:christoffel_bound}. In this regime, both FISTA and Yogi reach the same non-zero convex minimum, and $\mathcal{E}_2(\bm{\pi}^*)$ follows the exponential law $\mathcal{E}_2\approx c_p\exp(-\alpha_p q)$ all the way down to $\mathcal{E}_2\approx 2.5\times 10^{-2}$, with empirical decay rates $\alpha_3=1.00$ ($q\in[5,7]$, $R^2=1.000$), $\alpha_5=0.271$ ($q\in[9,22]$, $R^2=0.996$), and $\alpha_7=0.071$ ($q\in[14,60]$, $R^2=0.996$).
    \item \textbf{Scaling of the decay rate and full-coverage transition ($q\geq q_*$):} In two dimensions, the bottleneck for full coverage of a $B\times B$ grid is the four corner bins $[0,1/B]^2$, where both coordinates must simultaneously approach the boundary and the Markov--Stieltjes maximum weight~\eqref{eq:christoffel_bound} scales as $\mathcal{O}(p^{-4})$. As a result, the exponential decay rate $\alpha_p$ decreases roughly by a factor of $3.7\text{--}3.8$ each time $p$ increases by two, and the critical point count $q_*$ needed to enter the feasible regime grows from $q_*=8$ ($0.67\,K_3$) for $p=3$, to $q_*\in[23,25]$ ($\approx 1.04\,K_5$) for $p=5$, and $q_*\in[61,70]$ ($\approx 1.7\,K_7$) for $p=7$. Once $q\geq q_*$, all $4489$ bins are covered and both discrepancies drop by more than five orders of magnitude to $\mathcal{E}_2=1.70\times 10^{-8}$ ($\mathcal{E}_\infty=1.61\times 10^{-7}$) at $p=3,q=8$, $\mathcal{E}_2=6.48\times 10^{-8}$ ($\mathcal{E}_\infty=2.92\times 10^{-7}$) at $p=5,q=25$, and $\mathcal{E}_2=2.43\times 10^{-7}$ ($\mathcal{E}_\infty=8.49\times 10^{-7}$) at $p=7,q=70$, comfortably satisfying the continuum coercivity condition $\mathcal{E}_\infty<1$ of \cref{propDRMStability}.
\end{enumerate}

\subsection{Effect of weight positivity}
\label{sec:results_sign}

To isolate the impact of enforcing strictly positive weights ($w_i>0$) versus allowing negative weights ($w_i\in\R$), \autoref{tab:pos_vs_neg} (selected configurations; all 18 matched pairs in \autoref{tab:pos_vs_neg_full}) and \autoref{fig:2d_l1_vs_q}b compare positive and signed two-dimensional trunk-space ensembles at matched $(p,q,B,n)$.

\begin{table}[t]
\centering
\caption{Summary comparison of positive ($+$) and signed ($-$) two-dimensional trunk-space ensembles at selected matched $(p,q)$ with $B=67$ ($M=4489$ bins, $n=400{,}000$). For positive rules, $\bar{\kappa}=\kappa_{\max}=1$ identically. On each row, the lower $\mathcal{E}_2$ is shown in bold (and $\mathcal{E}_\infty<10^{-6}$ is also highlighted). The complete 18-pair comparison is reported in \autoref{tab:pos_vs_neg_full} (\cref{app:full_tables}).}
\label{tab:pos_vs_neg}
\footnotesize
\setlength{\tabcolsep}{5.5pt}
\begin{tabular}{rr|rr|rrrr}
\toprule
 & & \multicolumn{2}{c|}{Positive ($w_i>0$, $\bar{\kappa}=1$)} & \multicolumn{4}{c}{Signed ($w_i\in\R$)} \\
$p$ & $q$ & $\mathcal{E}_2$ & $\mathcal{E}_\infty$ & $\mathcal{E}_2$ & $\mathcal{E}_\infty$ & $\bar{\kappa}$ & $\kappa_{\max}$ \\
\midrule
3 &  5 & $1.53\times 10^{0}$ & $6.89$ & $\mathbf{1.31\times 10^{0}}$ & $5.42$ & $1.20$ & $6.49$ \\
3 &  7 & $\mathbf{2.05\times 10^{-1}}$ & $1.00$ & $3.80\times 10^{-1}$ & $1.39$ & $1.52$ & $6.67$ \\
3 &  9 & $\mathbf{7.45\times 10^{-8}}$ & $\mathbf{2.44\times 10^{-7}}$ & $1.46\times 10^{-1}$ & $0.81$ & $2.05$ & $8.68$ \\
\addlinespace
5 &  9 & $7.58\times 10^{-1}$ & $2.30$ & $\mathbf{5.14\times 10^{-1}}$ & $1.65$ & $1.67$ & $6.06$ \\
5 & 15 & $\mathbf{1.87\times 10^{-1}}$ & $0.93$ & $2.10\times 10^{-1}$ & $0.90$ & $2.87$ & $53.13$ \\
5 & 25 & $\mathbf{6.48\times 10^{-8}}$ & $\mathbf{2.92\times 10^{-7}}$ & $2.11\times 10^{-2}$ & $0.40$ & $5.00$ & $362.36$ \\
\addlinespace
7 & 17 & $5.90\times 10^{-1}$ & $2.13$ & $\mathbf{2.79\times 10^{-1}}$ & $0.90$ & $2.05$ & $11.68$ \\
7 & 36 & $1.65\times 10^{-1}$ & $1.00$ & $\mathbf{1.20\times 10^{-1}}$ & $0.57$ & $4.13$ & $50.90$ \\
7 & 49 & $6.57\times 10^{-2}$ & $0.84$ & $\mathbf{2.36\times 10^{-2}}$ & $0.30$ & $6.06$ & $96.83$ \\
\bottomrule
\end{tabular}
\end{table}

The results in \autoref{tab:pos_vs_neg} and \autoref{fig:2d_l1_vs_q}b reveal a clear and consistent interaction between weight positivity, Stage-1 spatial exploration, and Stage-2 bias reduction across all orders $p\in\{3,5,7\}$:
\begin{enumerate}
    \item \textbf{Modest advantage of signed weights at small $q$:} Near the minimum point count ($q\in\{5,6\}$ for $p=3$, $q\in[9,13]$ for $p=5$, and $q\in[17,49]$ for $p=7$), allowing negative weights yields a lower projected discrepancy $\mathcal{E}_2$ than strictly positive weights (for instance, $0.279$ vs.\ $0.590$ at $p=7, q=17$, and $0.514$ vs.\ $0.758$ at $p=5, q=9$), because sign cancellation partially relaxes the Markov--Stieltjes boundary constraint~\eqref{eq:christoffel_bound}.
    \item \textbf{Degeneration of unconstrained weights as $q$ increases:} Because the exactness equations~\eqref{eq:moment_conditions} are linear in the weights $\bm{w}\in\R^q$ and non-linear in the node coordinates $(\bm{x},\bm{y})$, leaving $\bm{w}$ unconstrained during Stage-1 gradient descent allows the optimiser to satisfy exactness primarily by creating cancelling positive and negative weights at interior points rather than pushing nodes into the boundary and corners. Consequently, as $q$ increases, the mean weight amplification $\bar{\kappa}$ of signed rules grows monotonically ($1.20\to 2.05$ for $p=3$, $1.67\to 5.00$ for $p=5$, and $2.05\to 6.06$ for $p=7$, with worst-case $\kappa_{\max}$ reaching $362.4$), and the uniform-probability discrepancy $\mathcal{E}_{2,\mathrm{unif}}$ remains severe ($3.54\text{--}6.27$ for $p=5$, and worsening from $1.79$ to $2.92$ for $p=7$).
    \item \textbf{Positivity as a geometric regulariser in Stage~1:} Enforcing $w_i>0$ ($\kappa(Q_j)=1$) prevents sign cancellation and forces Stage~1 to move quadrature points toward the boundary and corners of $[0,1]^2$ to match the moments. As a result, the positive-weight curve crosses below the signed-weight curve at $q=7$ for $p=3$ and $q=15$ for $p=5$, and reaches $\mathcal{E}_2<3\times 10^{-7}$ once full coverage is attained, whereas unconstrained signed ensembles remain above $\mathcal{E}_2\sim 2\times 10^{-2}$ with large weight amplification.
\end{enumerate}

\subsection{Validation beyond the training partition}
\label{sec:frequency_validation}

To verify how the histogram-matching guarantee generalises beyond the training partition $\mathcal{P}_h$ ($B=67$), we evaluate the ensembles both on held-out partitions and on smooth non-polynomial and oscillatory test integrands. First, evaluating the $B=67$ FISTA-optimised positive ensembles on a coarser grid ($B'=35$), a half-bin shifted grid of the same resolution ($B'=67$ shifted by $1/(2B)$), and a finer grid ($B'=100$) yields $\mathcal{E}_2(B'=35)\in[3.4\times 10^{-2},9.4\times 10^{-2}]$, $\mathcal{E}_2(B'=67\text{-shift})\in[1.0\times 10^{-1},2.1\times 10^{-1}]$, and $\mathcal{E}_2(B'=100)\in[9.5\times 10^{-2},2.4\times 10^{-1}]$ across 1D ($p\in\{3,5,7,11\}$) and 2D ($p=3,q=9$ and $p=5,q=25$), compared with $\mathcal{E}_{2,\mathrm{unif}}\in[0.34,1.85]$ prior to Stage~2.

Second, we evaluate the expectation bias
\begin{equation}
    b_f
    =
    \abs{\E_{\bm{\pi}}[\mathcal{Q}_{\bm{\pi}}(f)]-I(f)}
    \label{eq:absolute_bias_test}
\end{equation}
and the single-call estimator standard deviation
\begin{equation}
    \sigma_f
    =
    \sqrt{\V_{\bm{\pi}}[\mathcal{Q}_{\bm{\pi}}(f)]}
    \label{eq:variance_test}
\end{equation}
on the oscillatory cosine modes $g_k(x)=\cos(2\pi kx)$ in 1D and $f_{k,k}(x_1,x_2)=\cos(2\pi kx_1)\cos(2\pi kx_2)$ in 2D (for which $I(g_k)=I(f_{k,k})=0$ for all $k\geq 1$), as well as smooth non-polynomial test functions.

\begin{figure}[t]
    \centering
    \includegraphics[width=\linewidth]{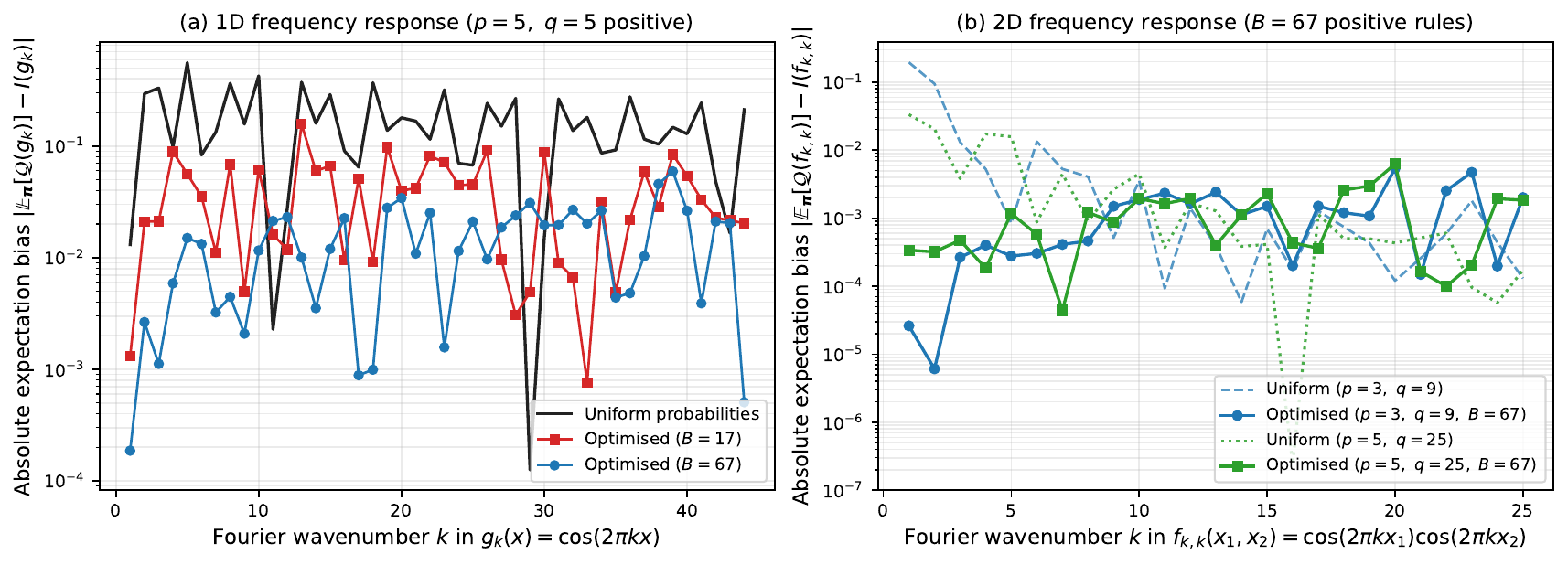}
    \caption{Fourier frequency-response validation showing the absolute expectation bias $\abs{\E_{\bm{\pi}}[\mathcal{Q}_{\bm{\pi}}(f)]-I(f)}$ as a function of wavenumber $k$: (a) 1D positive ensemble ($p=5, q=5$) with uniform probabilities ($\pi_j=1/n$) versus FISTA-optimised probabilities trained at resolutions $B=17$ and $B=67$; (b) 2D positive trunk-space ensembles ($p=3, q=9$ and $p=5, q=25$) with uniform versus FISTA-optimised ($B=67$) probabilities on $f_{k,k}(x_1,x_2)=\cos(2\pi kx_1)\cos(2\pi kx_2)$.}
    \label{fig:fourier_validation}
\end{figure}

\begin{table}[t]
\centering
\caption{Expectation bias $b_f=\abs{\E_{\bm{\pi}}[\mathcal{Q}_{\bm{\pi}}(f)]-I(f)}$ and single-call standard deviation $\sigma_f=\sqrt{\V_{\bm{\pi}}[\mathcal{Q}_{\bm{\pi}}(f)]}$ on smooth polynomial, non-polynomial, and oscillatory test functions for representative 1D and 2D positive ensembles ($B=67$), compared against $q$-point Monte Carlo ($\mathrm{MC}$, which has $b_f=0$). In 2D, $u^*(x_1,x_2)=10((x_1-\tfrac{1}{2})^2+(x_2-\tfrac{1}{2})^2-\tfrac{1}{6})\sin(\pi x_1)\sin(\pi x_2)$ is the Deep-Ritz manufactured solution. Bold entries highlight the lower expectation bias $b_f$ (Uniform vs.\ FISTA) and lower standard deviation $\sigma_f$ (FISTA vs.\ MC) on each row.}
\label{tab:test_functions}
\footnotesize
\setlength{\tabcolsep}{5pt}
\begin{tabular}{ll|rr|rr|r}
\toprule
 & & \multicolumn{2}{c|}{Uniform ($\pi_j=1/n$)} & \multicolumn{2}{c|}{Optimised (FISTA $\bm{\pi}^*$)} & \multicolumn{1}{c}{MC ($q$ pts)} \\
Ensemble & Test integrand $f$ & $b_f$ & $\sigma_f$ & $b_f$ & $\sigma_f$ & $\sigma_f$ \\
\midrule
1D $p=5, q=5$   & $x^5-2x^3+x\in\mathcal{V}_5$    & $2.80\times 10^{-15}$ & $2.41\times 10^{-14}$ & $\mathbf{1.72\times 10^{-15}}$ & $\mathbf{2.02\times 10^{-14}}$ & $4.28\times 10^{-2}$ \\
1D $p=5, q=5$   & $e^x\sin(2\pi x)$               & $1.76\times 10^{-2}$  & $1.70\times 10^{-2}$  & $\mathbf{2.42\times 10^{-4}}$  & $\mathbf{1.42\times 10^{-2}}$  & $5.45\times 10^{-1}$ \\
1D $p=5, q=5$   & $\cos(8\pi x)$ ($k=4$)          & $9.82\times 10^{-2}$  & $2.77\times 10^{-1}$  & $\mathbf{5.89\times 10^{-3}}$  & $\mathbf{2.70\times 10^{-1}}$  & $3.16\times 10^{-1}$ \\
\addlinespace
1D $p=7, q=7$   & $e^x\sin(2\pi x)$               & $9.63\times 10^{-4}$  & $9.72\times 10^{-4}$  & $\mathbf{1.16\times 10^{-5}}$  & $\mathbf{7.74\times 10^{-4}}$  & $4.61\times 10^{-1}$ \\
1D $p=11, q=11$ & $e^x\sin(2\pi x)$               & $5.76\times 10^{-7}$  & $5.20\times 10^{-7}$  & $\mathbf{1.12\times 10^{-8}}$  & $\mathbf{4.79\times 10^{-7}}$  & $3.68\times 10^{-1}$ \\
1D $p=11, q=11$ & $\cos(8\pi x)$ ($k=4$)          & $2.29\times 10^{-1}$  & $2.53\times 10^{-1}$  & $\mathbf{2.11\times 10^{-3}}$  & $2.37\times 10^{-1}$           & $\mathbf{2.13\times 10^{-1}}$ \\
\addlinespace
2D $p=3, q=9$   & $u^*(x_1,x_2)$                  & $1.06\times 10^{-1}$  & $9.94\times 10^{-2}$  & $\mathbf{3.24\times 10^{-4}}$  & $\mathbf{1.61\times 10^{-1}}$  & $1.65\times 10^{-1}$ \\
2D $p=3, q=9$   & $\cos(4\pi x_1)\cos(4\pi x_2)$  & $9.45\times 10^{-2}$  & $1.82\times 10^{-1}$  & $\mathbf{6.04\times 10^{-6}}$  & $1.94\times 10^{-1}$           & $\mathbf{1.67\times 10^{-1}}$ \\
2D $p=5, q=25$  & $u^*(x_1,x_2)$                  & $1.68\times 10^{-2}$  & $1.97\times 10^{-2}$  & $\mathbf{1.84\times 10^{-4}}$  & $\mathbf{2.89\times 10^{-2}}$  & $9.92\times 10^{-2}$ \\
2D $p=5, q=25$  & $\cos(4\pi x_1)\cos(4\pi x_2)$  & $2.04\times 10^{-2}$  & $1.08\times 10^{-1}$  & $\mathbf{3.20\times 10^{-4}}$  & $1.15\times 10^{-1}$           & $\mathbf{1.00\times 10^{-1}}$ \\
\bottomrule
\end{tabular}
\end{table}

\autoref{fig:fourier_validation} and \autoref{tab:test_functions} highlight three key properties:
\begin{enumerate}
    \item \textbf{Bandwidth of bias control:} In \autoref{fig:fourier_validation}a, increasing the training resolution from $B=17$ to $B=67$ lowers the expectation bias on $\cos(2\pi kx)$ by roughly a factor of four across resolved wavenumbers ($k\ll B$), in direct agreement with the $\mathcal{O}(k/B)$ Lipschitz remainder term $\norm{\nabla(f-v)}_{L^\infty}/B$ in \cref{prop:continuous_bias_bound}.
    \item \textbf{Simultaneous bias and variance reduction on smooth integrands:} Because every rule in the ensemble is exact on $\mathcal{V}_p$, the polynomial Taylor component of smooth integrands such as $e^x\sin(2\pi x)$ is integrated with zero error and zero variance in every realisation. As shown in \autoref{tab:test_functions}, at $p=7, q=7$ and $p=11, q=11$ the single-call standard deviation $\sigma_f$ is $595\times$ and $7.7\times 10^5$ times smaller than $q$-point Monte Carlo, respectively, while Stage-2 probability optimisation reduces the residual non-polynomial bias $b_f$ by an additional factor of $50\text{--}83\times$.
    \item \textbf{2D oscillatory and Deep-Ritz integrands:} In two dimensions (\autoref{fig:fourier_validation}b and \autoref{tab:test_functions}), FISTA probability optimisation reduces the expectation bias on $u^*(x_1,x_2)$ by $327\times$ ($p=3,q=9$) and $91\times$ ($p=5,q=25$) and suppresses low-frequency cosine bias by two to four orders of magnitude without inflating the estimator standard deviation.
\end{enumerate}

%%%%%%%%%%%%%%%%%%%%%%%%%%%%%%%%%%%%%%%%%%%%%%%%%%%%%%%%%%%%%%%%%%%%%%%%%%%%%%%
\section{Application to the Deep-Ritz method}
\label{sec:deepritz}
%%%%%%%%%%%%%%%%%%%%%%%%%%%%%%%%%%%%%%%%%%%%%%%%%%%%%%%%%%%%%%%%%%%%%%%%%%%%%%%

\subsection{Model problem}

Following the benchmark setup of~\cite{taylor2026stochastic}, we consider the Poisson equation
\begin{equation}
-\Delta u = f \quad \text{in } \Omega=(0,1)^d, \qquad u = 0 \quad \text{on } \partial\Omega,
\label{eq:poisson}
\end{equation}
with source term $f=-\Delta u^*$ prescribed by the smooth manufactured solution
\begin{equation}
u^*(\bm{x}) = 10\left(\|\bm{x}-\bm{x}_0\|_2^2-\frac{d}{12}\right)\prod_{i=1}^d \sin(\pi x_i), \qquad \bm{x}_0=\left(\tfrac12,\dots,\tfrac12\right)^\top.
\label{eq:exact_solution}
\end{equation}
The Deep-Ritz method~\cite{E2018} approximates $u^*$ by minimising the variational energy
\begin{equation}
\mathcal{J}(u) = \int_\Omega e_u(\bm{x})\,\mathrm{d}\bm{x}, \qquad e_u(\bm{x}) := \frac12|\nabla u(\bm{x})|^2 - f(\bm{x})\,u(\bm{x}).
\label{eq:ritz_energy}
\end{equation}
The trial function is parameterised as $u_\theta(\bm{x})=\varphi(\bm{x})\,\mathcal{N}_\theta(\bm{x})$, where $\mathcal{N}_\theta$ is a fully connected neural network with three hidden layers of $30$ neurons, hyperbolic tangent ($\tanh$) activations, and a linear output layer without bias, and $\varphi(\bm{x})=c_d\prod_{i=1}^d x_i(1-x_i)$ enforces the homogeneous Dirichlet boundary condition in strong form~\cite{riveraQuadratureRulesSolving2022}, with $c_d$ scaling $\varphi$ to unit $H^1_0(\Omega)$ seminorm. The network parameters $\theta$ are initialised identically across all runs and optimised using Adam (learning rate $10^{-3}$, $\beta_1=0.9$, $\beta_2=0.999$) for $10^5$ iterations in 1D and $2\times10^4$ iterations in 2D.

At every optimisation step, $\Omega$ is partitioned into uniform elements (intervals in 1D, squares in 2D), and the integral in \cref{eq:ritz_energy} is estimated by drawing an independent deterministic rule from the stochastic ensemble $\mathcal{Q}_{\bm{\pi}}$ on each element; we denote the resulting training loss by $\widehat{\mathcal{J}}(u_\theta)$. For a target budget of $N$ points per step, we select the fewest elements yielding at least $N$ evaluations, taking $N\in\{6,20,200\}$ in 1D and $N\in\{128,512,2048\}$ in 2D (the exact evaluation counts $N_q$ are listed in \autoref{tab:ritz_errors}). We compare four quadrature strategies:
\begin{itemize}
\item standard uniform Monte Carlo sampling (MC), with $N$ independent uniformly distributed points of equal weight;
\item stratified Monte Carlo sampling ($P_0$), with one uniformly distributed point per element;
\item the proposed ensembles with uniform probabilities over their active rules ($\pi_j=1/n_{\mathrm{act}}$, for which $\mathcal{E}_\infty\in[1.04,9.95]$ in 1D and $\mathcal{E}_\infty\in[0.96,2.23]$ in 2D);
\item the proposed ensembles with FISTA-optimised probabilities ($\bm{\pi}^*$, for which $\mathcal{E}_\infty<8.5\times 10^{-7}$).
\end{itemize}
We select one positive-weight ensemble per odd order in the feasible regime $q\geq q_*$ (\cref{sec:point_scaling}): $(p,q)=(3,4)$, $(5,5)$, $(7,7)$ and $(11,11)$ in 1D, and $(3,9)$, $(5,25)$ and $(7,70)$ in 2D. In 1D at $N=20$, we also include the signed ensemble $(p,q)=(9,7)$ ($N_q=21$, $\bar{\kappa}=2.12$) with FISTA probabilities to illustrate the stability risk of negative weights.

\subsection{Perturbation of the energy functional}
\label{sec:perturbation_energy}

In an idealised continuum situation where an equality of the form \cref{eq:hist_bias_identity} holds for all integrable $f$---and not only for functions in the finite-dimensional histogram space $\mathcal{H}_h$---with a single weighting function $W_h\in L^\infty(\Om)$, we can quantify in a more precise manner the effect of spatial bias when using stochastic quadrature to approximate the loss functional in \cref{eq:ritz_energy}. Under this idealisation, the expected value of the loss function is given by the perturbed energy functional
\begin{equation}
    \mathcal{J}_{W_h}(u)
    =
    \int_\Om
    W_h(\bm{x})
    \left(
        \frac{1}{2}\abs{\nabla u(\bm{x})}^2
        -
        f(\bm{x})u(\bm{x})
    \right)
    \dx.
    \label{eq:weighted_energy}
\end{equation}
We interpret $\mathcal{J}_{W_h}$ as the effective loss functional seen by the optimiser in intermediate training regimes, before finite-ensemble effects become apparent. Once finite-ensemble effects become dominant---since any finite pool of rules evaluates the integrand only on a finite set of nodes---the expected discrete loss fails to admit lower bounds and catastrophic overfitting may occur~\cite{riveraQuadratureRulesSolving2022}.

Even within this continuum idealisation, the relationship between minimisers of $\mathcal{J}_{W_h}(u)$ and the true minimiser $u^*$ is delicate: \cite{taylor2026stochastic} construct explicit weights $(W_h)_{h>0}$ for which $\mathcal{J}_{W_h}(u)\to\mathcal{J}(u)$ pointwise for all smooth $u$, yet the minimisers of $\mathcal{J}_{W_h}$ converge in $L^2$ to an erroneous solution. The following stability bound (proved in \cref{appDRMStability}) establishes that, in the continuum limit, controlling the $L^\infty$ bias $\mathcal{E}_\infty(\bm{\pi})=\norm{W_h-1}_{L^\infty(\Om)}$ below one directly bounds the $H_0^1(\Om)$ error of the perturbed Deep-Ritz minimiser, motivating the minimisation of $\mathcal{E}_\infty(\bm{\pi})$ in Stage~2.

\begin{proposition}[Energy-norm stability of perturbed Deep-Ritz minimisers]\label{propDRMStability}
Let $\Om$ be a bounded Lipschitz domain, $f\in L^2(\Omega)$ and $g\in H^{\frac{1}{2}}(\partial\Omega)$. Let $W_h\in L^\infty(\Om)$ satisfy $\norm{W_h-1}_{L^\infty(\Om)}<1$. Let $u^*,u_{W_h}^*$ denote the minimisers of $\mathcal{J}(u)$ and $\mathcal{J}_{W_h}(u)$, respectively, over $\{u\in H^1(\Om):u|_{\partial\Om}=g\}$. Then
\begin{equation}\label{eqLinfEstimate}
\norm{u^*-u_{W_h}^*}_{H^1_0(\Om)}\leq\frac{\norm{W_h-1}_{L^\infty(\Om)}}{1-\norm{W_h-1}_{L^\infty(\Om)}}\left(\norm{\nabla u^*}_{L^2(\Om)}+C_P\norm{f}_{L^2(\Om)}\right),
\end{equation}
where $C_P$ is the Poincar\'e constant of $\Omega$, satisfying $\norm{\varphi}_{L^2(\Omega)}\leq C_P\norm{\varphi}_{H^1_0(\Omega)}$ for all $\varphi\in H^1_0(\Om)$.
\end{proposition}
\begin{proof}
Deferred to \cref{appDRMStability}.
\end{proof}

\subsection{Deep-Ritz convergence results}
\label{sec:deep_ritz_results}

\begin{figure}[t]
\centering
\includegraphics[width=\linewidth]{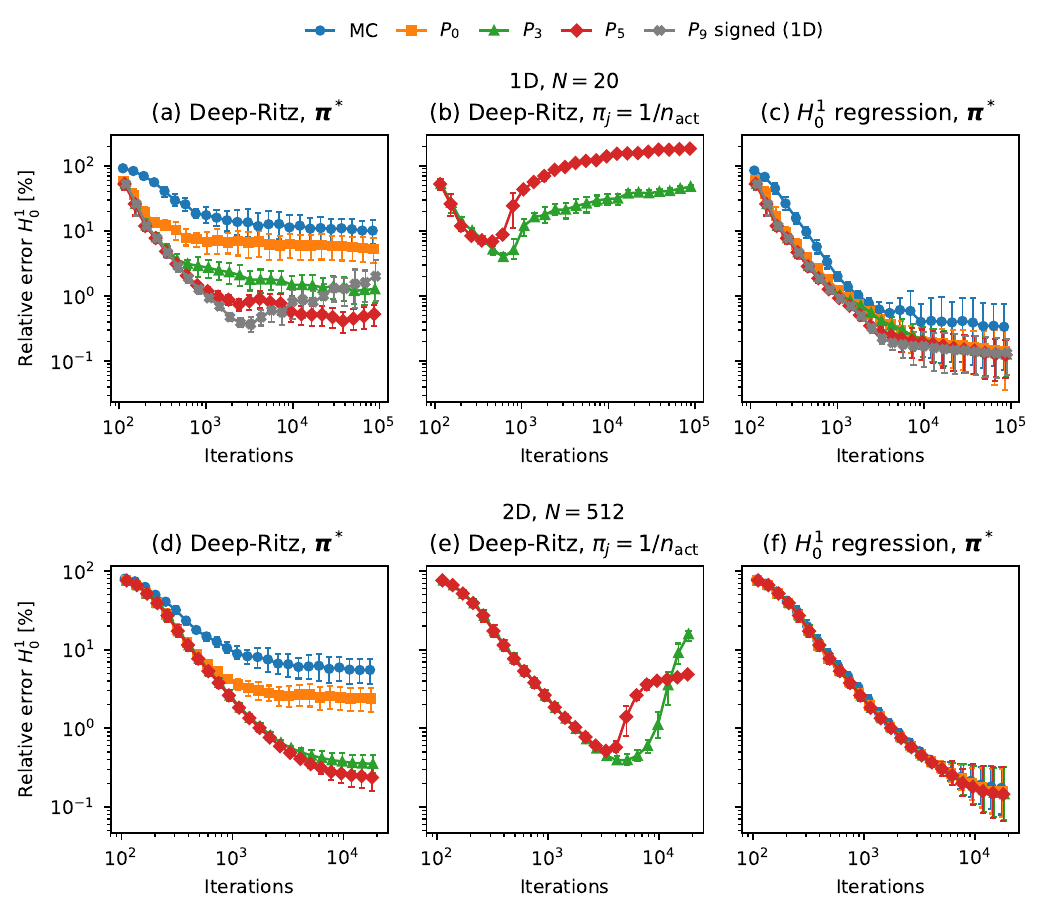}
\caption{Evolution of the relative $H^1_0$ error at the intermediate target budgets ($N=20$ in 1D, $N=512$ in 2D): Deep-Ritz with (a,~d) FISTA probabilities $\bm{\pi}^*$ and (b,~e) uniform probabilities over the active rules ($\pi_j=1/n_{\mathrm{act}}$), and (c,~f) $H^1_0$ regression with FISTA probabilities (\cref{sec:pinn_comparison}). $P_p$ denotes the positive-weight ensemble exact on $\mathcal{V}_p$, namely $(p,q)=(3,4)$ and $(5,5)$ in 1D and $(3,9)$ and $(5,25)$ in 2D, and $P_9$ signed denotes the 1D signed ensemble $(9,7)$ with FISTA probabilities, shown in panels (a) and (c). MC and $P_0$ do not depend on the rule probabilities and are shown in (a,~c,~d,~f). Each marker shows the mean error over one of 25 logarithmically spaced iteration intervals, with bars spanning the 10th to 90th percentiles.}
\label{fig:ritz_errors}
\end{figure}

\begin{figure}[t]
\centering
\includegraphics[width=\linewidth]{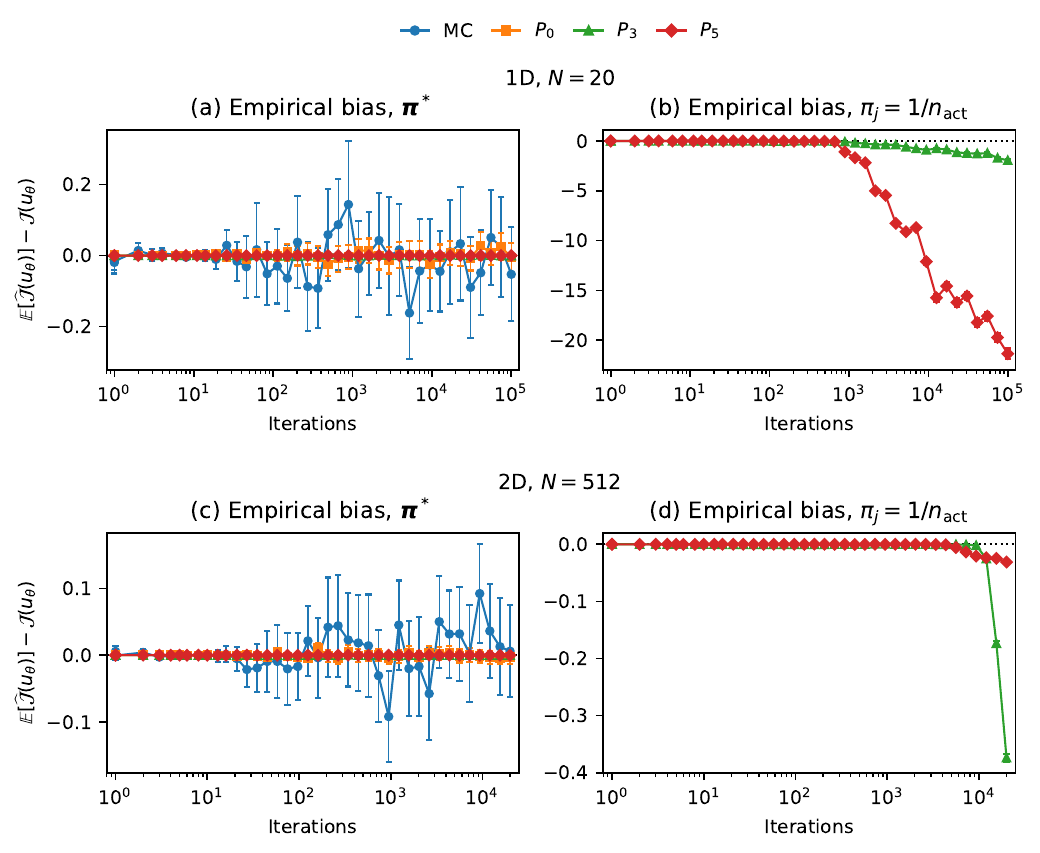}
\caption{Empirical bias of the Deep-Ritz training loss, $\mathbb{E}[\widehat{\mathcal{J}}(u_\theta)]-\mathcal{J}(u_\theta)$, during the training runs of \autoref{fig:ritz_errors} ($N=20$ in 1D, $N=512$ in 2D), with (a,~c) FISTA probabilities $\bm{\pi}^*$ and (b,~d) uniform probabilities over the active rules ($\pi_j=1/n_{\mathrm{act}}$). At 39 logarithmically spaced iterations (the initial network is shown at iteration one), the network is frozen, the expectation is estimated from $1000$ independent draws of the quadrature, and $\mathcal{J}(u_\theta)$ is computed with the Gauss--Legendre reference rule. Bars span $\pm 2$ standard errors of the estimated mean. Note the different vertical scales. Ensemble labels as in \autoref{fig:ritz_errors}.}
\label{fig:bias}
\end{figure}

\autoref{fig:ritz_errors} shows the evolution of the relative $H^1_0(\Omega)$ error at the intermediate budgets ($N=20$ in 1D, $N=512$ in 2D), evaluated against $u^*$ using a high-order Gauss--Legendre reference rule, and \autoref{tab:ritz_errors} summarises the final errors across all ensembles and budgets. \autoref{fig:bias} complements these results by measuring the bias of the quadrature rules during training.

\begin{table}[t]
\centering
\caption{Relative $H^1_0$ error (\%) of the Deep-Ritz solution at the end of training, computed as the mean over the last of the 25 logarithmically spaced iteration intervals used in \autoref{fig:ritz_errors}, for standard Monte Carlo (MC), stratified Monte Carlo ($P_0$), and the positive-weight ensembles $(p,q)$ with uniform ($\pi_j=1/n_{\mathrm{act}}$) and FISTA-optimised ($\bm{\pi}^*$) probabilities. $N$ denotes the target budget and $N_q$ the actual number of evaluations per step for the three target budgets. Bold entries mark the lowest error in each budget column (separately for 1D and 2D).}
\label{tab:ritz_errors}
\footnotesize
\setlength{\tabcolsep}{5.5pt}
\begin{tabular}{ll|r|rrr}
\toprule
 & & & \multicolumn{3}{c}{Relative $H^1_0$ error (\%)} \\
Method & Probabilities & $N_q$ & $N=6$ & $N=20$ & $N=200$ \\
\midrule
1D MC & -- & 6/20/200 & 13.5 & 10.1 & 5.79 \\
1D $P_0$ & -- & 6/20/200 & 11.8 & 5.31 & 0.908 \\
\addlinespace
1D $p=3, q=4$ & Uniform ($1/n_{\mathrm{act}}$) & 8/20/200 & 71.5 & 47.8 & 0.195 \\
1D $p=3, q=4$ & FISTA ($\bm{\pi}^*$) & 8/20/200 & 7.54 & 1.28 & 0.089 \\
\addlinespace
1D $p=5, q=5$ & Uniform ($1/n_{\mathrm{act}}$) & 10/20/200 & 205 & 184 & 0.078 \\
1D $p=5, q=5$ & FISTA ($\bm{\pi}^*$) & 10/20/200 & 2.71 & 0.527 & 0.078 \\
\addlinespace
1D $p=7, q=7$ & Uniform ($1/n_{\mathrm{act}}$) & 7/21/203 & 58.1 & 46.3 & 0.079 \\
1D $p=7, q=7$ & FISTA ($\bm{\pi}^*$) & 7/21/203 & 5.56 & 0.471 & 0.078 \\
\addlinespace
1D $p=11, q=11$ & Uniform ($1/n_{\mathrm{act}}$) & 11/22/209 & 65.8 & 23.1 & \textbf{0.077} \\
1D $p=11, q=11$ & FISTA ($\bm{\pi}^*$) & 11/22/209 & \textbf{0.816} & \textbf{0.449} & \textbf{0.077} \\
\midrule
 & & & $N=128$ & $N=512$ & $N=2048$ \\
\midrule
2D MC & -- & 128/512/2048 & 7.79 & 5.53 & 3.82 \\
2D $P_0$ & -- & 144/529/2116 & 4.59 & 2.39 & 1.12 \\
\addlinespace
2D $p=3, q=9$ & Uniform ($1/n_{\mathrm{act}}$) & 144/576/2304 & 28.1 & 15.9 & 0.171 \\
2D $p=3, q=9$ & FISTA ($\bm{\pi}^*$) & 144/576/2304 & 2.06 & 0.354 & 0.150 \\
\addlinespace
2D $p=5, q=25$ & Uniform ($1/n_{\mathrm{act}}$) & 225/625/2500 & 9.36 & 4.85 & 0.133 \\
2D $p=5, q=25$ & FISTA ($\bm{\pi}^*$) & 225/625/2500 & 0.956 & \textbf{0.236} & \textbf{0.131} \\
\addlinespace
2D $p=7, q=70$ & Uniform ($1/n_{\mathrm{act}}$) & 280/630/2520 & 4.44 & 1.76 & 0.133 \\
2D $p=7, q=70$ & FISTA ($\bm{\pi}^*$) & 280/630/2520 & \textbf{0.898} & 0.274 & 0.135 \\
\bottomrule
\end{tabular}
\end{table}

Four clear conclusions emerge from \autoref{tab:ritz_errors}, \autoref{fig:ritz_errors} and \autoref{fig:bias}:
\begin{enumerate}
\item \textbf{Stage-2 probability optimisation is essential to suppress bias-induced drift:} Comparing \autoref{fig:ritz_errors}(a,d) with (b,e) highlights the decisive impact of Stage~2. Under uniform probabilities ($\pi_j=1/n_{\mathrm{act}}$), the error initially decreases but then grows steadily (after a few hundred iterations in 1D and a few thousand in 2D), reaching $23\text{--}184\%$ in 1D ($N=20$) and $1.76\text{--}15.9\%$ in 2D ($N=512$)---often far worse than standard Monte Carlo. Consistent with the continuum perturbation analysis in \cref{sec:perturbation_energy}, the empirical severity of this drift correlates with the uniform-probability discrepancy $\mathcal{E}_\infty$: 1D $(5,5)$ has the largest uniform discrepancy ($\mathcal{E}_\infty=9.95$) and grows to $184\%$, 2D $(3,9)$ ($\mathcal{E}_\infty=2.23$) drifts to $15.9\%$, whereas 2D $(7,70)$ ($\mathcal{E}_\infty=0.96<1$) degrades far more mildly to $1.76\%$. Replacing uniform sampling with FISTA-optimised probabilities ($\mathcal{E}_\infty<10^{-6}$) suppresses this drift for every positive-weight ensemble over the full training horizon.
\item \textbf{Large accuracy gains over Monte Carlo and stratified $P_0$:} Because MC and $P_0$ are unbiased, their comparatively high errors ($10.1\%$ and $5.31\%$ at $N=20$ in 1D; $5.53\%$ and $2.39\%$ at $N=512$ in 2D) stem from stochastic gradient variance. By combining polynomial exactness with negligible spatial bias, the FISTA-optimised positive ensembles reduce the relative $H^1_0$ error by $8\text{--}75\times$ over MC and $4\text{--}12\times$ over $P_0$ for $N\geq 20$ in 1D, and by $16\text{--}29\times$ over MC and $7\text{--}10\times$ over $P_0$ for $N\geq 512$ in 2D. At the largest budgets ($N=200$ in 1D, $N=2048$ in 2D), the element mesh is fine enough that the integrand is nearly polynomial on each element, so all polynomial orders reach the network approximation floor ($0.08\%$ in 1D, $0.13\text{--}0.15\%$ in 2D).
\item \textbf{Instability of negative weights despite zero histogram bias:} In \autoref{fig:ritz_errors}a, the signed 1D ensemble $(9,7)$ with FISTA probabilities initially reaches $0.4\%$ error but then drifts upward to $\sim 2\%$ late in training, despite having $\mathcal{E}_\infty=3.92\times 10^{-10}$. Because its rules contain negative weights ($\bar{\kappa}=2.12$), the neural network eventually exploits sub-bin negative-weight contributions to lower the discrete energy, directly confirming the sign-instability mechanism discussed in \cref{sec:weight_sign}.
\item \textbf{Bias, not variance, drives the drift under uniform probabilities:} \autoref{fig:bias} measures the bias of the training loss by freezing the network at 39 logarithmically spaced iterations and averaging $1000$ independent quadrature draws. For MC, $P_0$, and the FISTA-optimised positive-weight ensembles (\autoref{fig:bias}a,c), the bias is statistically zero throughout training, so their errors are variance-dominated. Under uniform probabilities (\autoref{fig:bias}b,d), the bias grows by several orders of magnitude, reaching $-21.4$ for 1D $(5,5)$ and $-0.37$ for 2D $(3,9)$, mirroring the error drift in \autoref{fig:ritz_errors}(b,e). Since every rule has positive weights and is exact on $\mathcal{V}_p$, its error in integrating $e_{u_\theta}$ on a uniform mesh of element size $h_{\mathrm{el}}$ is bounded by $C\,h_{\mathrm{el}}^{p+1}\abs{e_{u_\theta}}_{W^{p+1,\infty}(\Om)}$ with $C$ independent of the rule~\cite{taylor2026stochastic}. The same bound holds for the bias, whose growth thus indicates that the network develops unresolved high-frequency features, consistent with the bias-driven instability and overfitting mechanisms discussed in \cref{sec:perturbation_energy}.
\end{enumerate}

\subsection{Comparison with vanishing-residual losses}
\label{sec:pinn_comparison}

The acute sensitivity of the Deep-Ritz method to both quadrature variance and spatial bias originates in its sample-wise gradient. Differentiating the discrete energy $Q_j(e_{u_\theta})$ from \cref{eq:ritz_energy} yields
\begin{equation}
\nabla_\theta Q_j(e_{u_\theta}) = \sum_{i=1}^q w_{i,j}\left(\nabla u_\theta(\bm{x}_{i,j})\cdot\nabla\big(\nabla_\theta u_\theta(\bm{x}_{i,j})\big) - f(\bm{x}_{i,j})\,\nabla_\theta u_\theta(\bm{x}_{i,j})\right),
\label{eq:ritz_gradient}
\end{equation}
which applies $Q_j$ to $\nabla u_\theta\cdot\nabla v - f\,v$ with $v=\nabla_\theta u_\theta$. Although the continuous integral of this integrand vanishes at $u_\theta=u^*$ by the weak form of \cref{eq:poisson}, the discrete sum~\eqref{eq:ritz_gradient} vanishes in every realisation if the integrand lies in $\mathcal{V}_p$ on every element; otherwise, non-polynomial remainders generate persistent sample-to-sample gradient variance at $u^*$, while spatial bias shifts the effective objective toward a perturbed energy functional as modelled in \cref{propDRMStability}.

By contrast, losses whose non-negative integrand vanishes pointwise at the exact solution $u^*$---such as $H^1_0$ regression $\norm{\nabla(u^*-u_\theta)}_{L^2(\Om)}^2$ or residual-based physics-informed neural network (PINN) losses $\mathcal{L}_{\mathrm{PINN}}(u)=\norm{\Delta u+f}_{L^2(\Om)}^2$~\cite{Raissi2019}---behave very differently. In \autoref{fig:ritz_errors}(c,f), training with the $H^1_0$ regression loss drives all quadrature methods (including MC, $P_0$, and the signed $(9,7)$ ensemble) to comparable errors ($0.12\text{--}0.34\%$ in 1D and $0.14\text{--}0.17\%$ in 2D). Likewise, in complementary PINN experiments using the same network and ensembles with similar budgets, all methods converge to $\sim 0.1\%$ relative $H^2\cap H_0^1$ error with virtually no difference between uniform and FISTA-optimised probabilities, because any strictly positive weighted residual $\int_\Om W_h(\Delta u+f)^2\dx$ retains the same global minimiser $u^*$ regardless of spatial bias. This contrast pinpoints where the proposed framework delivers its largest practical benefit: variational energy formulations such as the Deep-Ritz method, where both high-order variance reduction and spatial unbiasedness are indispensable.

%%%%%%%%%%%%%%%%%%%%%%%%%%%%%%%%%%%%%%%%%%%%%%%%%%%%%%%%%%%%%%%%%%%%%%%%%%%%%%%
\section{Discussion}
\label{sec:discussion}
%%%%%%%%%%%%%%%%%%%%%%%%%%%%%%%%%%%%%%%%%%%%%%%%%%%%%%%%%%%%%%%%%%%%%%%%%%%%%%%

\subsection{Role of the design parameters}

The behaviour of the proposed construction is governed by four coupled parameters:
\begin{enumerate}
    \item \textbf{Polynomial order $p$ and space dimension $K=\dim(\mathcal{V}_p)$:} Increasing $p$ eliminates the variance and bias of all polynomial modes up to degree $p$ (\cref{prop:continuous_bias_bound}), substantially reducing the estimator standard deviation on smooth integrands (\autoref{tab:test_functions}) and lowering Deep-Ritz errors at small point budgets (\autoref{tab:ritz_errors}), while increasing the number of exactness conditions $K$.
    \item \textbf{Point count $q$:} As established in \cref{sec:point_scaling,sec:results_2d}, $q$ governs the transition between the boundary-limited regime ($q_{\min}\leq q<q_*$, where $\mathcal{E}_2(\bm{\pi}^*)\approx c_p\exp(-\alpha_p q)$) and the feasible regime ($q\geq q_*$, where all bins are covered and both $\mathcal{E}_2$ and $\mathcal{E}_\infty$ drop below $10^{-6}$). In one dimension, positive-weight rules reach full bin coverage at $q_*\approx\lceil\frac{3}{4}K\rceil$. In two-dimensional trunk spaces on a $B\times B$ grid ($B=67$), the bottleneck is populating the four corner bins $[0,1/B]^2$, where the Markov--Stieltjes maximum weight scales as $\mathcal{O}(p^{-4})$; consequently, the ratio $q_*/K$ increases with polynomial order ($q_*=8\approx 0.67\,K_3$ for $p=3$, $q_*\in[23,25]\approx 1.04\,K_5$ for $p=5$, and $q_*\in[61,70]\approx 1.7\,K_7$ for $p=7$).
    \item \textbf{Weight positivity:} Enforcing $w_i>0$ guarantees $\kappa(Q_j)=1$, preserves integrand non-negativity, and acts as an essential geometric regulariser in Stage~1 by preventing interior sign cancellation and forcing points to spread toward the domain boundary and corners (\cref{sec:results_sign}). The Deep-Ritz experiments (\autoref{fig:ritz_errors}a) confirm the practical importance of this constraint: even when $\mathcal{E}_\infty<10^{-9}$, a signed ensemble such as 1D $(9,7)$ drifts upward late in training as the neural network exploits negative-weight evaluations.
    \item \textbf{Spatial dimension $d$ and partition resolution $B$:} The partition resolution $B$ controls unresolved intra-bin variations at rate $\mathcal{O}(B^{-1})$ (\cref{prop:continuous_bias_bound} and \autoref{fig:fourier_validation}), while the total number of bins grows as $M=B^d$.
\end{enumerate}

\subsection{Point-count reduction and where unbiasedness matters}

As demonstrated in \cref{prop:generic_interpolation} and \autoref{tab:vandermonde_baseline}, $K$ random nodes suffice almost surely to integrate a $K$-dimensional polynomial space if arbitrary signed weights are accepted, but the resulting Vandermonde rules suffer from severe weight amplification ($\kappa_{\mathrm{med}}\sim 10^2\text{--}10^4$) and virtually zero probability of positive weights. Conversely, classical Gaussian rules have positive weights and small $q$, but zero spatial randomness.

The principal contribution of the proposed two-stage framework is the constructive generation of ensembles that simultaneously achieve:
\begin{enumerate}
    \item exactness on $\mathcal{V}_p$ in every single realisation;
    \item strictly positive weights ($\kappa(Q_j)=1$) at point counts $q$ below or comparable to tensor-product Gaussian rules in multidimensional trunk spaces;
    \item convex minimisation of the projected expectation bias ($\mathcal{E}_2<3\times 10^{-7}$ and $\mathcal{E}_\infty<9\times 10^{-7}$, satisfying the continuum coercivity condition $\mathcal{E}_\infty<1$ of \cref{propDRMStability} with wide margin);
    \item orders-of-magnitude lower variance than Monte Carlo on smooth integrands.
\end{enumerate}

Our PDE validation in \cref{sec:deepritz} also clarifies \emph{which} neural PDE formulations benefit most from this construction. For vanishing-residual losses such as $H_0^1$ regression and PINNs, the integrand vanishes pointwise at $u^*$ and any strictly positive spatial weight leaves the exact solution as the global minimiser; consequently, both Monte Carlo and uniform-probability ensembles perform comparably. For variational energy formulations such as the Deep-Ritz method, however, the integrand does not vanish at $u^*$ and spatial bias shifts the effective objective toward a perturbed energy functional: there, combining polynomial exactness, strict weight positivity, and Stage-2 probability optimisation suppresses the severe divergence of uniform sampling and delivers $8\text{--}75\times$ (1D) and $16\text{--}29\times$ (2D) error reductions over Monte Carlo. Measuring the bias of the training loss during Deep-Ritz training (\autoref{fig:bias}) confirms this mechanism: under uniform probabilities, the bias grows by several orders of magnitude and prevents convergence to an accurate solution, whereas with FISTA-optimised probabilities it remains statistically zero and the remaining error is variance-dominated. Both bias and variance decrease as the number of integration points increases (\autoref{tab:ritz_errors}), at the expense of a higher computational cost.

\subsection{Limitations}

The method has four main limitations. First, as shown in \cref{prop:finite_impossibility}, a finite ensemble of point-evaluation rules cannot be unbiased for all continuous functions; unbiasedness holds on $\mathcal{V}_p\oplus\mathcal{H}_h$, while smooth remainders obey the $\mathcal{O}(B^{-1})$ bound of \cref{prop:continuous_bias_bound}, and in neural PDE training finite-ensemble overfitting can still occur once unresolved high-frequency features dominate~\cite{riveraQuadratureRulesSolving2022}. Second, the Cartesian histogram partition scales as $M=B^d$ and Stage-1 generation grows with $K$, restricting direct histogram matching in this study to one and two dimensions; extending the framework to three-dimensional elements or higher-dimensional domains via sparse, radial, or random Fourier feature discrepancies remains an open direction. Third, achieving spatial diversity and full corner coverage requires larger point counts $q$ than deterministic Gaussian rules, and Stage~2 cannot populate bins that are unreachable by Stage~1 when $q<q_*$. Fourth, while initialising FISTA from the uniform distribution preserves large effective ensemble sizes ($n_{\mathrm{eff}}\sim 10^3\text{--}10^4$), adding an explicit Tikhonov term $\frac{\lambda}{2}\norm{\bm{\pi}}_2^2$ to \cref{eq:quadratic_program} can directly trade off projected bias against $n_{\mathrm{eff}}$ when desired.

%%%%%%%%%%%%%%%%%%%%%%%%%%%%%%%%%%%%%%%%%%%%%%%%%%%%%%%%%%%%%%%%%%%%%%%%%%%%%%%
\section{Conclusions}
\label{sec:conclusions}
%%%%%%%%%%%%%%%%%%%%%%%%%%%%%%%%%%%%%%%%%%%%%%%%%%%%%%%%%%%%%%%%%%%%%%%%%%%%%%%

We have presented a two-stage framework for constructing stochastic quadrature rules that combine deterministic polynomial exactness with controlled spatial bias. In Stage~1, overparameterised exactness optimisation generates a large, symmetrised pool of rules exact on a predefined polynomial or trunk space $\mathcal{V}_p$. In Stage~2, the rule-selection probabilities are optimised so that the expected weighted point distribution matches a uniform spatial distribution on a Cartesian partition of size $M=B^d$.

Formulating Stage~2 as a smooth convex quadratic program minimising $\mathcal{L}_2(\bm{\pi})=\mathcal{E}_2(\bm{\pi})^2$ over the probability simplex and solving it via symmetry-reduced FISTA (\autoref{alg:unbiasing}) reduces the projected $L^2$ discrepancy $\mathcal{E}_2$ by four to six orders of magnitude relative to the non-convex Stage-1 Yogi parameterisation on feasible rule pools. Our theoretical analysis identifies the $L^\infty$ histogram discrepancy $\mathcal{E}_\infty$ as the natural worst-case bias for $L^1$ histogram functions and derives an explicit $H_0^1$ energy-norm stability bound for perturbed Deep-Ritz minimisers in an idealised continuum limit requiring $\mathcal{E}_\infty<1$ (\cref{propDRMStability}), complemented by the $L^2$ and $L^1$ discrepancies ($\mathcal{E}_1\leq\mathcal{E}_2\leq\mathcal{E}_\infty$) and a continuous-to-projected error decomposition for Lipschitz integrands (\cref{prop:continuous_bias_bound}). We also characterise the two-regime scaling of $\mathcal{E}_2$ with respect to the point budget $q$: an exponential decay $\mathcal{E}_2\approx c_p\exp(-\alpha_p q)$ in the boundary-limited regime followed by an abrupt drop below $3\times 10^{-7}$ once $q$ crosses the full-coverage threshold $q_*$.

Numerical experiments in 1D ($p\in\{3,5,7,9,11\}$, $n=20{,}000$) and 2D trunk spaces ($p\in\{3,5,7\}$, $n=400{,}000$) confirm these findings: positive-weight ensembles reach $\mathcal{E}_2<2.3\times 10^{-7}$ ($\mathcal{E}_\infty<3.9\times 10^{-7}$) in 1D and $\mathcal{E}_2<2.5\times 10^{-7}$ ($\mathcal{E}_\infty<8.5\times 10^{-7}$) in 2D ($p=3,q=8$; $p=5,q=25$; $p=7,q=70$), while reducing single-call standard deviation on smooth non-polynomial integrands by up to five orders of magnitude compared with Monte Carlo. Comparing positive and unconstrained signed weights in 2D further reveals that weight positivity acts as an essential spatial regulariser during Stage~1 in addition to preserving integrand non-negativity ($\bar{\kappa}=1$). Finally, Deep-Ritz benchmarks for the Poisson equation confirm the practical relevance of both mechanisms: Stage-2 probability optimisation suppresses the severe training divergence observed under uniform rule probabilities (where errors grow up to $184\%$ in 1D and $15.9\%$ in 2D), strict weight positivity prevents the late-stage drift observed with signed rules, and the resulting positive-weight ensembles outperform Monte Carlo by $8\text{--}75\times$ in 1D and $16\text{--}29\times$ in 2D at matched evaluation budgets. Measuring the bias of the training loss further shows that biased ensembles prevent convergence to an accurate solution, an effect most prominent in the Deep-Ritz method. The bias and the variance of the ensembles can be partially mitigated by increasing the number of integration points, at the expense of a higher computational cost.

%%%%%%%%%%%%%%%%%%%%%%%%%%%%%%%%%%%%%%%%%%%%%%%%%%%%%%%%%%%%%%%%%%%%%%%%%%%%%%%
\section*{Acknowledgements}
%%%%%%%%%%%%%%%%%%%%%%%%%%%%%%%%%%%%%%%%%%%%%%%%%%%%%%%%%%%%%%%%%%%%%%%%%%%%%%%

This work has received funding from: the Spanish Ministry of Science, Innovation and Universities (MICIU/AEI/10.13039/501100011033) through projects PID2023-146678OB-I00, PID2024-156173OA-I00 (cofunded by the European Union), and the ``BCAM Severo Ochoa'' accreditation of excellence CEX2021-001142-S; and the Basque Government through the BERC 2022--2025 programme, the EGOKIA (KK-2026/00050) project through ELKARTEK; the Consolidated Research Group MATHMODE (IT1456-22), the BCAM-IKUR-UPV/EHU Group (cofunded by European Union NextGenerationEU/PRTR).

T. Teijeiro is supported by the grant RYC2021-032853-I funded by MICIU/AEI/10.13039/501100011033 and by the European Union NextGenerationEU/PRTR.

David Pardo has also received funding from the European Union's Horizon Europe research and innovation programme under the Marie Sklodowska-Curie Actions MSCA-DN-101119556 (IN-DEEP), and MSCA-SE-101342459 (MOST-PINN).

%%%%%%%%%%%%%%%%%%%%%%%%%%%%%%%%%%%%%%%%%%%%%%%%%%%%%%%%%%%%%%%%%%%%%%%%%%%%%%%
\section*{Data availability}
%%%%%%%%%%%%%%%%%%%%%%%%%%%%%%%%%%%%%%%%%%%%%%%%%%%%%%%%%%%%%%%%%%%%%%%%%%%%%%%

The source code for rule generation and probability optimisation, an interactive notebook, and representative 1D and 2D stochastic quadrature rule ensembles (together with a script to reproduce all configurations) are publicly available at \url{https://github.com/Mathmode/biased-controlled-quadrature}.

%%%%%%%%%%%%%%%%%%%%%%%%%%%%%%%%%%%%%%%%%%%%%%%%%%%%%%%%%%%%%%%%%%%%%%%%%%%%%%%
\section*{Declaration of competing interest}
%%%%%%%%%%%%%%%%%%%%%%%%%%%%%%%%%%%%%%%%%%%%%%%%%%%%%%%%%%%%%%%%%%%%%%%%%%%%%%%

The authors declare that they have no known competing financial interests or personal relationships that could have appeared to influence the work reported in this paper.

\bibliography{bibliography}
\appendix

\section{Proof of \cref{propDRMStability}}\label{appDRMStability}
First, we note that minimisers of $\mathcal{J}_{W_h}$ exist, as the condition $\norm{W_h-1}_{L^\infty(\Omega)}<1$ implies that $\essinf\limits_{\bm{x}\in\Om} W_h(\bm{x})\geq 1-\norm{W_h-1}_{L^\infty(\Omega)}>0$ and $\norm{W_h f}_{L^2(\Om)}\leq 2\norm{f}_{L^2(\Om)}<+\infty$. The corresponding minimisers $u^*,u_{W_h}^*$ satisfy the weak Euler--Lagrange equations
\begin{equation}
\begin{split}
0=&\int_\Om \nabla u^*(\bm{x})\cdot\nabla \varphi(\bm{x})-f(\bm{x})\varphi(\bm{x})\,\dx,\\
0=&\int_\Om W_h(\bm{x})\nabla u_{W_h}^*(\bm{x})\cdot\nabla \varphi(\bm{x})-W_h(\bm{x})f(\bm{x})\varphi(\bm{x})\,\dx,
\end{split}
\end{equation}
for all $\varphi\in H^1_0(\Om)$. It holds that
\begin{equation}
\begin{split}
&\int_\Om W_h(\bm{x})\left(\nabla u^*(\bm{x})-\nabla u_{W_h}^*(\bm{x})\right)\cdot\nabla \varphi(\bm{x})\,\dx\\
=& \int_\Om (W_h(\bm{x})-1)\nabla u^*(\bm{x})\cdot\nabla \varphi(\bm{x}) + \nabla u^*(\bm{x})\cdot\nabla \varphi(\bm{x})-W_h(\bm{x})\nabla u_{W_h}^*(\bm{x})\cdot\nabla\varphi(\bm{x})\,\dx\\
=& \int_\Om (W_h(\bm{x})-1)\nabla u^*(\bm{x})\cdot\nabla \varphi(\bm{x})-(W_h(\bm{x})-1)f(\bm{x})\varphi(\bm{x})\,\dx.
\end{split}
\end{equation}
Taking $\varphi=u^*-u_{W_h}^*\in H^1_0(\Omega)$,
\begin{equation}
\begin{split}
&\int_\Om W_h(\bm{x})\abs{\nabla u^*(\bm{x})-\nabla u_{W_h}^*(\bm{x})}^2\,\dx\\
=& \int_\Om (W_h(\bm{x})-1)\left(\nabla u^*(\bm{x})\cdot(\nabla u^*(\bm{x})-\nabla u_{W_h}^*(\bm{x}))-f(\bm{x})(u^*(\bm{x})-u_{W_h}^*(\bm{x}))\right)\,\dx\\
\leq & \norm{W_h-1}_{L^\infty(\Om)}\left(\norm{\nabla u^*}_{L^2(\Omega)}\norm{\nabla u^*-\nabla u^*_{W_h}}_{L^2(\Omega)}+\norm{f}_{L^2(\Omega)}\norm{ u^*- u_{W_h}^*}_{L^2(\Omega)}\right)\\
\leq & \norm{W_h-1}_{L^\infty(\Om)}\norm{u^*-u_{W_h}^*}_{H^1_0(\Om)}\left(\norm{\nabla u^*}_{L^2(\Om)}+C_P\norm{f}_{L^2(\Om)}\right).
\end{split}
\end{equation}
Further estimating
\begin{equation}
\begin{split}
\left(1-\norm{W_h-1}_{L^\infty(\Om)}\right)\norm{u^*-u_{W_h}^*}_{H^1_0(\Om)}^2\leq & \left(\essinf\limits_{\bm{x}\in\Om}W_h(\bm{x})\right)\norm{u^*-u_{W_h}^*}_{H^1_0(\Om)}^2\\
\leq &\int_\Om W_h(\bm{x})\abs{\nabla u^*(\bm{x})-\nabla u_{W_h}^*(\bm{x})}^2\,\dx,
\end{split}
\end{equation}
we obtain
\begin{equation}
\norm{u^*-u_{W_h}^*}_{H^1_0(\Om)}\leq \frac{\norm{W_h-1}_{L^\infty(\Om)}}{1-\norm{W_h-1}_{L^\infty(\Om)}}\left(\norm{\nabla u^*}_{L^2(\Om)}+C_P\norm{f}_{L^2(\Om)}\right).
\end{equation}

\clearpage
\section{Complete numerical characterisation tables}
\label{app:full_tables}

This appendix compiles the complete Stage-2 probability-optimisation metrics for all 1D and 2D ensembles summarised in \cref{sec:results}, including the space dimension $K$, effective ensemble size $n_{\mathrm{eff}}$, and maximum rule selection probability $\max\pi_j$.

\begin{table}[htbp]
\centering
\caption{Complete characterisation of all 20 one-dimensional stochastic quadrature ensembles on $\Om=[0,1]$ ($B=67$ bins, $n=20{,}000$ candidate rules per pool) optimised via symmetry-reduced FISTA (\autoref{alg:unbiasing}), alongside the Stage-1 Yogi optimiser ($\mathcal{E}_{2,\mathrm{Yogi}}$). For positive rules ($+$), $\bar{\kappa}=\kappa_{\max}=1$. Bold entries mark feasible ensembles ($\mathcal{E}_2,\mathcal{E}_\infty<10^{-6}$).}
\label{tab:1D_rules_full}
\footnotesize
\setlength{\tabcolsep}{3.6pt}
\begin{tabular}{rrrcrrrrrrrr}
\toprule
$p$ & $q$ & $K$ & Sign & $n_{\mathrm{act}}$ & $n_{\mathrm{eff}}$ & $\max\pi_j$ & $\mathcal{E}_{2,\mathrm{unif}}$ & $\mathcal{E}_2$ & $\mathcal{E}_\infty$ & $\bar{\kappa}$ & $\mathcal{E}_{2,\mathrm{Yogi}}$ \\
\midrule
 3 &  3 &  4 & $-$ &  6342 & 1012.3 & $2.69\times 10^{-3}$ & $2.30$ & $\mathbf{4.11\times 10^{-10}}$ & $\mathbf{8.74\times 10^{-10}}$ & $1.20$ & $2.01\times 10^{-4}$ \\
 3 &  4 &  4 & $+$ & 13984 & 2792.6 & $1.49\times 10^{-3}$ & $1.54$ & $\mathbf{2.69\times 10^{-10}}$ & $\mathbf{5.61\times 10^{-10}}$ & $1.00$ & $2.25\times 10^{-4}$ \\
\midrule
 5 &  4 &  6 & $-$ &   232 &   90.9 & $2.73\times 10^{-2}$ & $2.29$ & $3.35\times 10^{-2}$ & $1.05\times 10^{-1}$ & $1.23$ & $4.24\times 10^{-2}$ \\
 5 &  5 &  6 & $+$ &  6460 &  819.1 & $3.84\times 10^{-3}$ & $1.85$ & $\mathbf{7.57\times 10^{-9}}$ & $\mathbf{1.20\times 10^{-8}}$ & $1.00$ & $6.88\times 10^{-4}$ \\
 5 &  6 &  6 & $+$ & 16412 & 2457.0 & $1.34\times 10^{-3}$ & $1.32$ & $\mathbf{9.55\times 10^{-10}}$ & $\mathbf{2.25\times 10^{-9}}$ & $1.00$ & $1.49\times 10^{-3}$ \\
 5 &  7 &  6 & $+$ & 17902 & 3799.7 & $8.85\times 10^{-4}$ & $0.99$ & $\mathbf{6.36\times 10^{-10}}$ & $\mathbf{2.19\times 10^{-9}}$ & $1.00$ & $9.53\times 10^{-4}$ \\
\midrule
 7 &  5 &  8 & $-$ &    92 &   43.1 & $4.36\times 10^{-2}$ & $2.27$ & $1.39\times 10^{-1}$ & $6.84\times 10^{-1}$ & $1.34$ & $1.41\times 10^{-1}$ \\
 7 &  6 &  8 & $+$ &   700 &  219.1 & $1.24\times 10^{-2}$ & $1.73$ & $\mathbf{5.08\times 10^{-9}}$ & $\mathbf{1.02\times 10^{-8}}$ & $1.00$ & $2.25\times 10^{-3}$ \\
 7 &  7 &  8 & $+$ & 10684 &  923.4 & $3.83\times 10^{-3}$ & $1.35$ & $\mathbf{1.40\times 10^{-9}}$ & $\mathbf{2.33\times 10^{-9}}$ & $1.00$ & $7.66\times 10^{-4}$ \\
 7 &  8 &  8 & $+$ & 19350 & 1959.7 & $1.85\times 10^{-3}$ & $1.08$ & $\mathbf{1.50\times 10^{-9}}$ & $\mathbf{2.89\times 10^{-9}}$ & $1.00$ & $4.43\times 10^{-4}$ \\
\midrule
 9 &  6 & 10 & $-$ &    52 &   27.9 & $6.28\times 10^{-2}$ & $2.17$ & $2.28\times 10^{-1}$ & $5.77\times 10^{-1}$ & $1.20$ & $2.28\times 10^{-1}$ \\
 9 &  7 & 10 & $-$ &  7326 &  144.1 & $1.87\times 10^{-2}$ & $2.25$ & $\mathbf{7.22\times 10^{-11}}$ & $\mathbf{3.92\times 10^{-10}}$ & $2.12$ & $1.33\times 10^{-4}$ \\
 9 &  7 & 10 & $+$ &    62 &   40.9 & $4.33\times 10^{-2}$ & $1.63$ & $2.15\times 10^{-2}$ & $7.07\times 10^{-2}$ & $1.00$ & $2.66\times 10^{-2}$ \\
 9 &  8 & 10 & $+$ &  7028 &  359.9 & $7.48\times 10^{-3}$ & $1.29$ & $\mathbf{2.29\times 10^{-7}}$ & $\mathbf{3.82\times 10^{-7}}$ & $1.00$ & $1.58\times 10^{-3}$ \\
 9 &  9 & 10 & $+$ &  5412 &  828.9 & $4.46\times 10^{-3}$ & $1.03$ & $\mathbf{1.64\times 10^{-8}}$ & $\mathbf{4.42\times 10^{-8}}$ & $1.00$ & $6.84\times 10^{-4}$ \\
\midrule
11 &  7 & 12 & $-$ &    48 &   17.8 & $8.93\times 10^{-2}$ & $2.15$ & $2.81\times 10^{-1}$ & $7.21\times 10^{-1}$ & $1.27$ & $2.82\times 10^{-1}$ \\
11 &  8 & 12 & $+$ &    60 &   35.9 & $6.76\times 10^{-2}$ & $1.60$ & $3.10\times 10^{-2}$ & $1.28\times 10^{-1}$ & $1.00$ & $3.45\times 10^{-2}$ \\
11 &  9 & 12 & $+$ &   878 &  119.7 & $2.43\times 10^{-2}$ & $1.33$ & $\mathbf{1.26\times 10^{-7}}$ & $\mathbf{2.78\times 10^{-7}}$ & $1.00$ & $2.52\times 10^{-3}$ \\
11 & 10 & 12 & $+$ &  4368 &  455.2 & $9.10\times 10^{-3}$ & $1.12$ & $\mathbf{1.87\times 10^{-9}}$ & $\mathbf{5.50\times 10^{-9}}$ & $1.00$ & $9.64\times 10^{-4}$ \\
11 & 11 & 12 & $+$ &  5406 &  882.0 & $3.61\times 10^{-3}$ & $0.94$ & $\mathbf{3.52\times 10^{-10}}$ & $\mathbf{8.38\times 10^{-10}}$ & $1.00$ & $6.55\times 10^{-4}$ \\
\bottomrule
\end{tabular}
\end{table}

\begin{table}[htbp]
\centering
\caption{Complete characterisation of all 33 two-dimensional positive-weight ($w_i>0$, $\bar{\kappa}=1$) trunk-space ensembles on $\Om=[0,1]^2$ optimised with $B=67$ bins per direction ($M=4489$ bins, $n=400{,}000$ candidate rules) via symmetry-reduced FISTA (\autoref{alg:unbiasing}). Bold entries mark feasible ensembles ($\mathcal{E}_2,\mathcal{E}_\infty<10^{-6}$).}
\label{tab:2D_rules_full}
\footnotesize
\setlength{\tabcolsep}{4.5pt}
\begin{tabular}{rrrrrrrrrr}
\toprule
$p$ & $K$ & $q$ & $n_{\mathrm{act}}$ & $n_{\mathrm{eff}}$ & $\max\pi_j$ & $\mathcal{E}_{2,\mathrm{unif}}$ & $\mathcal{E}_2$ & $\mathcal{E}_\infty$ & $\mathcal{E}_{2,\mathrm{Yogi}}$ \\
\midrule
3 & 12 &  5 &   2520 &  1111.2 & $3.28\times 10^{-3}$ & $4.88$ & $1.53\times 10^{0}$ & $6.89\times 10^{0}$ & $1.53\times 10^{0}$ \\
3 & 12 &  6 &   3656 &  2176.8 & $1.00\times 10^{-3}$ & $1.73$ & $5.43\times 10^{-1}$ & $1.43\times 10^{0}$ & $5.43\times 10^{-1}$ \\
3 & 12 &  7 &   4224 &  2531.8 & $9.82\times 10^{-4}$ & $1.07$ & $2.05\times 10^{-1}$ & $1.00\times 10^{0}$ & $2.06\times 10^{-1}$ \\
3 & 12 &  8 &  49144 &  5058.0 & $1.16\times 10^{-3}$ & $0.81$ & $\mathbf{1.70\times 10^{-8}}$ & $\mathbf{1.61\times 10^{-7}}$ & $1.06\times 10^{-2}$ \\
3 & 12 &  9 & 206784 & 34866.1 & $2.68\times 10^{-4}$ & $0.65$ & $\mathbf{7.45\times 10^{-8}}$ & $\mathbf{2.44\times 10^{-7}}$ & $1.24\times 10^{-3}$ \\
\midrule
5 & 23 &  9 &   2264 &  1324.6 & $1.68\times 10^{-3}$ & $4.03$ & $7.58\times 10^{-1}$ & $2.30\times 10^{0}$ & $7.58\times 10^{-1}$ \\
5 & 23 & 10 &   2800 &  1607.8 & $1.62\times 10^{-3}$ & $1.94$ & $6.90\times 10^{-1}$ & $1.85\times 10^{0}$ & $6.90\times 10^{-1}$ \\
5 & 23 & 11 &   3208 &  1885.1 & $1.42\times 10^{-3}$ & $1.47$ & $5.56\times 10^{-1}$ & $1.50\times 10^{0}$ & $5.56\times 10^{-1}$ \\
5 & 23 & 12 &   3568 &  2012.9 & $1.47\times 10^{-3}$ & $1.20$ & $4.11\times 10^{-1}$ & $1.29\times 10^{0}$ & $4.11\times 10^{-1}$ \\
5 & 23 & 13 &   3872 &  2156.2 & $1.34\times 10^{-3}$ & $1.02$ & $3.13\times 10^{-1}$ & $1.00\times 10^{0}$ & $3.13\times 10^{-1}$ \\
5 & 23 & 14 &   4016 &  2158.7 & $1.38\times 10^{-3}$ & $0.89$ & $2.38\times 10^{-1}$ & $9.78\times 10^{-1}$ & $2.38\times 10^{-1}$ \\
5 & 23 & 15 &   4264 &  2291.8 & $1.23\times 10^{-3}$ & $0.79$ & $1.87\times 10^{-1}$ & $9.26\times 10^{-1}$ & $1.87\times 10^{-1}$ \\
5 & 23 & 16 &   4312 &  2217.2 & $1.48\times 10^{-3}$ & $0.70$ & $1.45\times 10^{-1}$ & $9.53\times 10^{-1}$ & $1.46\times 10^{-1}$ \\
5 & 23 & 17 &   4408 &  2138.7 & $1.47\times 10^{-3}$ & $0.63$ & $1.06\times 10^{-1}$ & $7.99\times 10^{-1}$ & $1.07\times 10^{-1}$ \\
5 & 23 & 18 &   4520 &  2169.2 & $1.43\times 10^{-3}$ & $0.57$ & $8.29\times 10^{-2}$ & $7.55\times 10^{-1}$ & $8.49\times 10^{-2}$ \\
5 & 23 & 20 &   4656 &  2110.9 & $1.50\times 10^{-3}$ & $0.48$ & $4.24\times 10^{-2}$ & $7.73\times 10^{-1}$ & --- \\
5 & 23 & 22 &   4616 &  1880.5 & $1.99\times 10^{-3}$ & $0.41$ & $2.49\times 10^{-2}$ & $3.93\times 10^{-1}$ & --- \\
5 & 23 & 25 & 340320 &  6133.0 & $1.13\times 10^{-3}$ & $0.34$ & $\mathbf{6.48\times 10^{-8}}$ & $\mathbf{2.92\times 10^{-7}}$ & $1.27\times 10^{-2}$ \\
\midrule
7 & 38 & 14 &   2184 &  1208.1 & $1.99\times 10^{-3}$ & $2.51$ & $6.87\times 10^{-1}$ & $2.60\times 10^{0}$ & $6.87\times 10^{-1}$ \\
7 & 38 & 15 &   2520 &  1386.0 & $1.84\times 10^{-3}$ & $1.80$ & $6.29\times 10^{-1}$ & $2.32\times 10^{0}$ & $6.29\times 10^{-1}$ \\
7 & 38 & 16 &   2568 &  1401.4 & $1.81\times 10^{-3}$ & $1.68$ & $6.04\times 10^{-1}$ & $2.18\times 10^{0}$ & $6.04\times 10^{-1}$ \\
7 & 38 & 17 &   2672 &  1392.6 & $1.73\times 10^{-3}$ & $1.53$ & $5.90\times 10^{-1}$ & $2.13\times 10^{0}$ & $5.90\times 10^{-1}$ \\
7 & 38 & 18 &   2752 &  1441.4 & $1.91\times 10^{-3}$ & $1.37$ & $5.76\times 10^{-1}$ & $2.27\times 10^{0}$ & $5.76\times 10^{-1}$ \\
7 & 38 & 19 &   2936 &  1620.7 & $1.81\times 10^{-3}$ & $1.25$ & $5.51\times 10^{-1}$ & $2.42\times 10^{0}$ & $5.51\times 10^{-1}$ \\
7 & 38 & 20 &   3160 &  1729.5 & $1.72\times 10^{-3}$ & $1.16$ & $5.16\times 10^{-1}$ & $2.41\times 10^{0}$ & $5.16\times 10^{-1}$ \\
7 & 38 & 21 &   3232 &  1636.6 & $2.33\times 10^{-3}$ & $1.08$ & $4.82\times 10^{-1}$ & $2.28\times 10^{0}$ & $4.82\times 10^{-1}$ \\
7 & 38 & 25 &   3528 &  1865.6 & $1.76\times 10^{-3}$ & $0.83$ & $3.62\times 10^{-1}$ & $1.85\times 10^{0}$ & $3.62\times 10^{-1}$ \\
7 & 38 & 28 &   3736 &  1790.7 & $1.86\times 10^{-3}$ & $0.70$ & $2.90\times 10^{-1}$ & $1.49\times 10^{0}$ & $2.90\times 10^{-1}$ \\
7 & 38 & 36 &   4168 &  2119.6 & $1.53\times 10^{-3}$ & $0.50$ & $1.65\times 10^{-1}$ & $1.00\times 10^{0}$ & $1.66\times 10^{-1}$ \\
7 & 38 & 49 &   4472 &  1969.7 & $2.09\times 10^{-3}$ & $0.37$ & $6.57\times 10^{-2}$ & $8.43\times 10^{-1}$ & $7.12\times 10^{-2}$ \\
7 & 38 & 51 &   4488 &  2074.7 & $1.66\times 10^{-3}$ & $0.35$ & $5.53\times 10^{-2}$ & $8.30\times 10^{-1}$ & $6.19\times 10^{-2}$ \\
7 & 38 & 60 &   4568 &  2137.6 & $2.08\times 10^{-3}$ & $0.31$ & $2.50\times 10^{-2}$ & $5.14\times 10^{-1}$ & --- \\
7 & 38 & 70 &  28008 &  3244.0 & $1.98\times 10^{-3}$ & $0.28$ & $\mathbf{2.43\times 10^{-7}}$ & $\mathbf{8.49\times 10^{-7}}$ & --- \\
\bottomrule
\end{tabular}
\end{table}

\begin{table}[htbp]
\centering
\caption{Complete comparison of all 18 matched positive ($+$) and signed ($-$) two-dimensional trunk-space ensembles with $B=67$ ($M=4489$ bins, $n=400{,}000$). For positive rules, $\bar{\kappa}=\kappa_{\max}=1$ identically. On each row, the lower $\mathcal{E}_2$ is shown in bold (and $\mathcal{E}_\infty<10^{-6}$ is also highlighted).}
\label{tab:pos_vs_neg_full}
\footnotesize
\setlength{\tabcolsep}{4.0pt}
\begin{tabular}{rrr|rrrr|rrrrrr}
\toprule
 & & & \multicolumn{4}{c|}{Positive weights ($w_i>0$, $\bar{\kappa}=1$)} & \multicolumn{6}{c}{Signed weights ($w_i\in\R$)} \\
$p$ & $K$ & $q$ & $n_{\mathrm{act}}$ & $n_{\mathrm{eff}}$ & $\mathcal{E}_2$ & $\mathcal{E}_\infty$ & $n_{\mathrm{act}}$ & $n_{\mathrm{eff}}$ & $\mathcal{E}_2$ & $\mathcal{E}_\infty$ & $\bar{\kappa}$ & $\kappa_{\max}$ \\
\midrule
3 & 12 &  5 &   2520 &  1111.2 & $1.53\times 10^{0}$ & $6.89$ &  3256 & 1296.3 & $\mathbf{1.31\times 10^{0}}$ & $5.42$ & $1.20$ & $6.49$ \\
3 & 12 &  6 &   3656 &  2176.8 & $5.43\times 10^{-1}$ & $1.43$ &  4096 & 1327.1 & $\mathbf{4.15\times 10^{-1}}$ & $1.56$ & $1.55$ & $67.58$ \\
3 & 12 &  7 &   4224 &  2531.8 & $\mathbf{2.05\times 10^{-1}}$ & $1.00$ &  3984 & 1562.9 & $3.80\times 10^{-1}$ & $1.39$ & $1.52$ & $6.67$ \\
3 & 12 &  8 &  49144 &  5058.0 & $\mathbf{1.70\times 10^{-8}}$ & $\mathbf{1.61\times 10^{-7}}$ &  4440 & 1510.2 & $2.13\times 10^{-1}$ & $1.00$ & $1.81$ & $7.14$ \\
3 & 12 &  9 & 206784 & 34866.1 & $\mathbf{7.45\times 10^{-8}}$ & $\mathbf{2.44\times 10^{-7}}$ &  5928 & 2258.1 & $1.46\times 10^{-1}$ & $0.81$ & $2.05$ & $8.68$ \\
\midrule
5 & 23 &  9 &   2264 &  1324.6 & $7.58\times 10^{-1}$ & $2.30$ &  3624 & 1246.3 & $\mathbf{5.14\times 10^{-1}}$ & $1.65$ & $1.67$ & $6.06$ \\
5 & 23 & 10 &   2800 &  1607.8 & $6.90\times 10^{-1}$ & $1.85$ &  3920 & 1294.0 & $\mathbf{3.85\times 10^{-1}}$ & $1.07$ & $2.08$ & $7.37$ \\
5 & 23 & 11 &   3208 &  1885.1 & $5.56\times 10^{-1}$ & $1.50$ &  4016 & 1244.2 & $\mathbf{3.37\times 10^{-1}}$ & $1.09$ & $2.30$ & $7.82$ \\
5 & 23 & 12 &   3568 &  2012.9 & $4.11\times 10^{-1}$ & $1.29$ &  3992 & 1095.1 & $\mathbf{3.26\times 10^{-1}}$ & $1.13$ & $2.48$ & $10.03$ \\
5 & 23 & 13 &   3872 &  2156.2 & $3.13\times 10^{-1}$ & $1.00$ &  4216 & 1170.5 & $\mathbf{2.64\times 10^{-1}}$ & $1.10$ & $2.49$ & $37.34$ \\
5 & 23 & 15 &   4264 &  2291.8 & $\mathbf{1.87\times 10^{-1}}$ & $0.93$ &  4768 & 1212.6 & $2.10\times 10^{-1}$ & $0.90$ & $2.87$ & $53.13$ \\
5 & 23 & 17 &   4408 &  2138.7 & $\mathbf{1.06\times 10^{-1}}$ & $0.80$ &  5432 & 1677.2 & $1.50\times 10^{-1}$ & $0.81$ & $3.36$ & $70.77$ \\
5 & 23 & 25 & 340320 &  6133.0 & $\mathbf{6.48\times 10^{-8}}$ & $\mathbf{2.92\times 10^{-7}}$ & 22864 & 6828.3 & $2.11\times 10^{-2}$ & $0.40$ & $5.00$ & $362.36$ \\
\midrule
7 & 38 & 17 &   2672 &  1392.6 & $5.90\times 10^{-1}$ & $2.13$ &  3920 & 1313.7 & $\mathbf{2.79\times 10^{-1}}$ & $0.90$ & $2.05$ & $11.68$ \\
7 & 38 & 19 &   2936 &  1620.7 & $5.51\times 10^{-1}$ & $2.42$ &  3880 & 1411.8 & $\mathbf{2.78\times 10^{-1}}$ & $1.11$ & $2.36$ & $20.47$ \\
7 & 38 & 25 &   3528 &  1865.6 & $3.62\times 10^{-1}$ & $1.85$ &  3984 & 1460.9 & $\mathbf{2.70\times 10^{-1}}$ & $1.10$ & $2.89$ & $28.61$ \\
7 & 38 & 36 &   4168 &  2119.6 & $1.65\times 10^{-1}$ & $1.00$ &  5336 & 1726.6 & $\mathbf{1.20\times 10^{-1}}$ & $0.57$ & $4.13$ & $50.90$ \\
7 & 38 & 49 &   4472 &  1969.7 & $6.57\times 10^{-2}$ & $0.84$ & 14160 & 4984.5 & $\mathbf{2.36\times 10^{-2}}$ & $0.30$ & $6.06$ & $96.83$ \\
\bottomrule
\end{tabular}
\end{table}
\end{document}